\documentclass[11pt,a4paper]{amsart}
\usepackage[T1]{fontenc}
\usepackage[utf8]{inputenc}
\usepackage{lmodern,microtype,amssymb,mathtools,enumitem}
\usepackage[margin=2.8cm]{geometry}
\usepackage[hidelinks]{hyperref}
\newtheorem{theorem}{Theorem}[section]
\newtheorem{thmx}{Theorem}

\newtheorem{lemma}[theorem]{Lemma}
\newtheorem{proposition}[theorem]{Proposition}
\newtheorem{corollary}[theorem]{Corollary}
\theoremstyle{definition}
\newtheorem{definition}[theorem]{Definition}
\newtheorem{example}[theorem]{Example}
\theoremstyle{remark}
\newtheorem{remark}[theorem]{Remark}
\numberwithin{equation}{section}
\newcommand{\C}{\mathbb C}\newcommand{\R}{\mathbb R}
\newcommand{\PP}{\mathcal P_{\mathbf d}}
\newcommand{\EE}{\mathcal E}
\DeclareMathOperator{\re}{Re}\DeclareMathOperator{\im}{Im}
\DeclareMathOperator{\minsp}{minsp}\DeclareMathOperator{\id}{Id}
\DeclareMathOperator{\grad}{grad}
\DeclarePairedDelimiter{\norm}{\lVert}{\rVert}
\DeclarePairedDelimiter{\abs}{\lvert}{\rvert}
\newcommand{\ip}[2]{\langle #1,#2\rangle}
\newcommand{\rip}[2]{\langle #1,#2\rangle_{\R}}
\title[BNQN finds roots of  generic square or underdetermined  systems]{BNQN always finds roots of  generic square or underdetermined systems of complex polynomial equations}
\author{Tuyen Trung Truong}
\address{Department of Mathematics, University of Oslo, Norway}
\email{tuyentt@math.uio.no}
\date{\today}
\begin{document}
\begin{abstract}
Let $f$ be a holomorphic map from an open subset of $\C^n$ to $\C^m$, with $m\le n$. We show that a nondegenerate critical point of $\|f\|^2$ which is not a zero of $f$ is always a saddle point, and we bound its index. We also show that a local minimum of $\|f\|^2$ which is not a zero of $f$ is never isolated: the fibre of $f$ through it contains a holomorphic curve. These are two purely local generalisations of a lemma of Shub and Smale, and they supply the details of its published proof, a one-line appeal to the maximum principle. As an application, we show that for a generic system of complex polynomials with the same number of equations as the number of variables (a square system), Backtracking New Q-Newton's method (BNQN) converges to a root of the system from every initial point outside a set of Lebesgue measure zero. For a generic system with fewer equations than unknowns (an underdetermined system), every cluster point of BNQN is a root, again for initial points outside a set of measure zero. Similar results in the analytic setting are also obtained. 
\end{abstract}
\maketitle

\section{Introduction} This paper supplies the missing details of the proof of a lemma in a paper by Shub and Smale \cite{SS}, and proves stronger versions of that lemma, which are purely local and need neither of the global hypotheses used in \cite{SS}. Then, combined with known properties of the algorithm BNQN, this leads to a consequence that BNQN can always find roots of a generic square system of complex polynomial equations, in a sense to be made precise later, and to an analogous statement for generic systems with fewer equations than unknowns. Similar results for systems of holomorphic equations are also obtained. 

Through the paper, we use the following standard definition. A saddle point of a $C^2$ function is a critical point whose Hessian matrix is invertible and has at least one positive and one negative eigenvalue. 

\subsection{A lemma of Shub and Smale}\label{ss:sslemma}
In \cite{SS}, Shub and Smale constructed iterative algorithms, using the complex rational operations and complex conjugation, which find zeros of a generic polynomial map $f:\C^n\to\C^n$ from almost every initial point. Please see the next subsection for more detail. Their first algorithm is of gradient descent type, with an explicit step size, for the function $g=\norm{f}^2$.  They work with maps $f$ of degree at most $d$ for which:
\begin{enumerate}[label=(\alph*)]
\item the homogeneous parts of degree $d$ of the coordinates of $f$ have no common zero except the origin;
\item $Df(z)$ is invertible at every zero $z$ of $f$;
\item $g$ is a Morse function, that is, all its critical points are nondegenerate.
\end{enumerate}
A descent method for $g$ can only be expected to converge to critical points of $g$, so one must exclude those which are not zeros of $f$. The key step is the following statement.

\begin{quote}
\textbf{\cite[Lemma 2]{SS}.} \emph{If $\grad g(\theta)=0$ and $f(\theta)\neq0$, then $\theta$ is not a local minimum of $g$.}
\end{quote}

The proof given in \cite{SS} is that this follows from the maximum principle. For $n=1$ this is a complete argument, applied to $1/f$. For $n>1$ more care is needed: there is no function $1/f$, and the maximum principle for the plurisubharmonic function $\norm{f}^2$ excludes local \emph{maxima}, not local minima. The maximum principle can still be used, but along a suitable holomorphic curve; see Theorem \ref{thm:B}. Moreover the conclusion fails for general holomorphic maps, so any proof has to use the hypotheses.

\begin{example}\label{ex:fail}
(i) Let $f(z_1,z_2)=(1,z_1)$. Then $\norm{f}^2=1+\abs{z_1}^2$ has a local minimum at every point of $\{z_1=0\}$, although $f$ has no zeros. These minima are degenerate.

(ii) Let $f:\C\to\C^2$, $f(z)=(1,z)$. Then $\norm{f}^2=1+\abs{z}^2$ has a \emph{nondegenerate} minimum at $0$, and $f(0)\ne0$. Here there are more equations than unknowns ($m=2>n=1$), which is excluded in Theorems \ref{thm:A} and \ref{thm:B}.
\end{example}

Our first result is that for systems with at most as many equations as unknowns (i.e. square or underdetermined systems), nondegeneracy alone is enough, and that it gives more precise information. No global assumption such as (a) is needed.

\begin{thmx}\label{thm:A}
Let $\Omega\subset\C^n$ be open, let $f:\Omega\to\C^m$ be holomorphic with $m\le n$, and let $\theta\in\Omega$ be a critical point of $\norm{f}^2$ with $f(\theta)\neq0$. Then $r:=\dim_{\C}\ker Df(\theta)\geq n-m+1\ge1$, and the (real) Hessian of $\norm{f}^2$ at $\theta$ is not positive definite. If this Hessian is nondegenerate, then the number $\iota$ of its negative eigenvalues, counted with multiplicity, satisfies
\[ r\le\iota\le n. \]
In particular $\theta$ is then a saddle point, with at least one negative and at least $n$ positive eigenvalues, and it is not a local minimum.
\end{thmx}

\begin{remark}
The nondegeneracy assumption in the second part of Theorem \ref{thm:A} cannot be omitted. For $n=1$, $f(z)=1+z^3$ and $\theta=0$, we have $f(\theta)\neq0$ and $r=1$, but the Hessian of $\norm f^2$ at $\theta$ is zero, so $\iota=0$.
\end{remark}

\begin{remark}\label{rem:nonsquare}
The bounds in Theorem \ref{thm:A} are sharp in $m$. For $f(z)=(1+z_m^2+\dots+z_n^2,\,z_1,\dots,z_{m-1})$ and $\theta=0$ we have $r=n-m+1$ and, with $F=\frac12\norm f^2$, $\nabla^2F(\theta)(v,v)=\sum_{k<m}\abs{v_k}^2+2\re\sum_{j\ge m}v_j^2$, so $\iota=n-m+1$. For $m=1$ we get $r=\iota=n$. In fact every pair $(r,\iota)$ with $n-m+1\le r\le\iota\le n$ occurs, and every $\iota\in[n-m+1,n]$ occurs on a nonempty open set of polynomial maps (Proposition \ref{prop:sharp}).The hypothesis $m\le n$ cannot be dropped: in Example \ref{ex:fail}(ii) we have $m=2>n=1$, $r=0$, and $\theta=0$ is a nondegenerate local minimum. The nondegeneracy assumption is satisfied generically: for polynomial maps $f:\C^n\to\C^m$ of given degrees outside a proper real algebraic subset, every critical point $\theta$ of $\norm f^2$ with $f(\theta)\ne0$ is nondegenerate (Proposition \ref{prop:genericnonroot}). For $m<n$, on the other hand, the roots of $f$ are always degenerate critical points of $\norm f^2$.
\end{remark}

Our second result concerns local minima which are not roots. It is also purely local.

\begin{thmx}\label{thm:B}
Let $\Omega\subset\C^n$ be open, let $f:\Omega\to\C^m$ be holomorphic with $m\le n$, and let $\theta\in\Omega$ be a local minimum of $\norm f^2$ with $w:=f(\theta)\ne0$. Then there are $\varepsilon>0$ and a nonconstant holomorphic map $\gamma:\{t\in\C:\abs t<\varepsilon\}\to\Omega$ with $\gamma(0)=\theta$ and $f(\gamma(t))=w$ for all $t$. In particular:
\begin{enumerate}[label=(\roman*)]
\item the fibre $f^{-1}(w)$ has positive dimension at $\theta$;
\item $\ker Df(\theta)\subset\ker\nabla^2F(\theta)$, where $F=\frac12\norm f^2$. In particular, $\dim_\R\ker\nabla^2F(\theta)\ge2r$, where $r=\dim_\C\ker Df(\theta)\ge n-m+1$.
\end{enumerate}
\end{thmx}

Theorems \ref{thm:A} and \ref{thm:B} are two different ways to generalise \cite[Lemma 2]{SS}. Both are purely local, and neither needs the global hypothesis (a) or the Morse condition (c). Theorem \ref{thm:A} concerns nondegenerate critical points. Under (c) it gives \cite[Lemma 2]{SS} without (a), and in addition the precise estimate $n-m+1\le r\le\iota\le n$ for the index. Theorem \ref{thm:B} concerns local minima, degenerate or not. Such a minimum $\theta$ with $f(\theta)\ne0$ is never isolated: the fibre $f^{-1}(f(\theta))$ contains a holomorphic curve through $\theta$, and the Hessian at $\theta$ vanishes on $\ker Df(\theta)$. If the fibres of $f$ are discrete, for instance under (a), then no such minimum exists, so Theorem \ref{thm:B} gives \cite[Lemma 2]{SS} under (a) without (c) (Corollary \ref{cor:minima}). The proofs of both theorems are elementary.

\begin{remark}[Related results]\label{rem:related}
The question how exactly \cite[Lemma 2]{SS} follows from the maximum principle was raised in \cite{MO}. The upper bound $\iota\le n$ in Theorem \ref{thm:A} is a case of a classical fact: critical points of a plurisubharmonic function on an $n$-dimensional complex manifold have index at most $n$. For strictly plurisubharmonic functions this is \cite[Corollary 3.4]{CE}, and the same proof works for plurisubharmonic functions such as $\norm f^2$. For the nondegenerate critical points of the distance function on a closed complex submanifold of $\C^N$, this bound is the key step in the proof of \cite[Theorem 1]{AF} by Andreotti and Frankel (pp.~715--716). For a single holomorphic function $h$ of $n$ variables, a nondegenerate critical point $\theta$ of $\abs h^2$ with $h(\theta)\ne0$ has index exactly $n$; see \cite[Lemma 4.1.4(iii)]{Y}. This is also the case $m=1$ of Theorem \ref{thm:A}, since then $r\ge n$, so $r=\iota=n$. We are not aware of a reference for the lower bound $r\le\iota$ in Theorem \ref{thm:A}.
\end{remark} 

\subsection{Shub and Smale's algorithms}\label{ss:ssalg}
In the same paper \cite{SS}, three root finding algorithms are defined, one of gradient type and two of Newton type. We describe them and what is proved about them in \cite{SS}. All three use explicit step sizes, given by closed formulas, and no line search.

\emph{(1) A gradient method for $n$ variables \cite[Section 2]{SS}.} For $f\in\PP$ let $g=\norm f^2$ and
\[ T_f(z)=z-h_z\nabla g(z),\qquad \frac1{h_z}=\sum_{i=2}^{\deg g}\Bigl(1+\frac{\norm{D^ig(z)}_0^2}{i!}\Bigr)\bigl(1+\norm{\nabla g(z)}^2\bigr)^{i-2}, \]
where $\norm{\cdot}_0$ is the Euclidean norm of the array of components of the $i$-th derivative $D^ig(z)$, an upper bound for its operator norm. This choice of $h_z<1$ guarantees, by a Taylor expansion of $g$, that $g(T_f(z))<g(z)$ whenever $\nabla g(z)\ne0$ \cite[Proposition 1]{SS}. The main result \cite[Theorem 2]{SS} is that for $f$ satisfying (a), (b) and (c), the iterates $T_f^k(z)$ converge to a root of $f$ for all $z$ in an open set of full measure. The proof uses (a) for boundedness, the descent property, and the avoidance of the critical points $\theta$ of $g$ with $f(\theta)\ne0$ \cite[Proposition 2]{SS}. The last step is based on \cite[Lemmas 2 and 3]{SS} (see Section \ref{ss:sslemma}) and on centre manifold theory. No rate of convergence is stated. At a root $z_0$ all eigenvalues of $DT_f(z_0)=I-h_{z_0}D\nabla g(z_0)$ lie in $(0,1)$, so the convergence is linear, not quadratic.

\emph{(2) A relaxed Newton method for one variable \cite[Section 3]{SS}.} For $f(z)=\sum_{i=0}^da_iz^i$ let $\phi(t)=\sum_{i=0}^dt^i$, $\norm f_{\max}=\max_i\abs{a_i}$, and
\[ k_z=\frac{\phi(\abs z)\abs{f'(z)}^2}{2\phi'(\abs z)^2\abs{f(z)}\norm f_{\max}},\qquad \rho(z)=\min(1,k_z),\qquad T_f(z)=z-\rho(z)\frac{f(z)}{f'(z)}. \]
If the zeros and the critical points of $f$ are all distinct, then the iterates converge to a zero of $f$ for all initial points outside a closed set of measure zero \cite[Theorem 3]{SS}. Moreover, $\rho\equiv1$ near the zeros, so $T_f$ is Newton's method there and the convergence is quadratic. The proof uses an estimate from Smale's $\alpha$-theory, $\rho(z)\le1/(2\alpha(z,f))$, which gives $\abs{f(T_f(z))}<\abs{f(z)}$ \cite[Proposition 3]{SS}, and the fact that the critical points $\theta$ of $f$ are saddle points of $T_f$, since $DT_f(\theta)$ has the eigenvalues $1\pm\abs\beta$ with $0<\abs\beta<1$ \cite[Proposition 5]{SS}.

\emph{(3) A relaxed Newton method for $n$ variables \cite[end of Section 3]{SS}.} For $f\in\PP$ let $\norm f_{\max}=\max_i\norm{D^if(0)}/i!$, with $\phi$ as above, and
\begin{gather*} K_f(z)=\frac{\phi(\norm z)}{2\norm{f(z)}\,\norm f_{\max}\,\phi'(\norm z)^2\,\norm{Df(z)^{-1}}^2},\\ \rho(z)=\min(1,K_f(z)),\qquad T_f(z)=z-\rho(z)Df(z)^{-1}f(z). \end{gather*}
If $Df$ is invertible at the roots of $f$, then $\rho\equiv1$ near the roots, so again $T_f$ is Newton's method there, with quadratic convergence. The map $T_f$ extends continuously to the hypersurface $\Sigma=\{z:\det Df(z)=0\}$ as the identity. Near $\Sigma$ it can be written with the adjugate matrix of $Df(z)$, and the descent property $\norm{f(T_f(z))}<\norm{f(z)}$ still holds. However, every point of $\Sigma$ is now a fixed point of $T_f$, and $\Sigma$ contains every critical point $\theta$ of $\norm f^2$ with $f(\theta)\ne0$, since $Df(\theta)^*f(\theta)=0$. No convergence theorem is proved in \cite{SS} for this method. The authors show that at points $\theta\in\Sigma$ satisfying several transversality conditions, the points converging to $\Sigma$ near $\theta$ form a set of measure zero. They note that generically there are points of $\Sigma$ where these conditions fail, even for $n=2$, and they leave the global question open \cite[Problems 1 and 2]{SS}.

However, an investigation by Sebastian Bjones S\o reide (manuscript in preparation, in a reading course in Fall 2026 under the author's guidance) reveals that these methods are usually very slow - even in dimensions $1$ and $2$ - and hence of limited practical use. The main reason for this slowness lies in the choice of $h_z$ and $\rho (z)$ in these algorithms. In contrast, the BNQN method - see the next subsection, has been tested in many different settings and dimensions (for both root finding and optimisation problems) and works very well. Moreover, Shub and Smale's algorithms use specialities of polynomials, while BNQN is flexible in that it can be applied to all $C^2$ functions.  

\subsection{Backtracking New Q-Newton's method}
New Q-Newton's method was introduced in \cite{TTNNNH} as a modification of Newton's method for optimization which avoids saddle points. Backtracking New Q-Newton's method (BNQN) \cite{T} adds Armijo's line search to it. We recall the algorithm for a $C^2$ function $F:\R^q\to\R$ with compact sublevel sets. For a symmetric matrix $A$, let $\minsp(A)$ be the smallest absolute value of an eigenvalue of $A$, and let $\abs{A}=(A^2)^{1/2}$.

\begin{definition}[BNQN]\label{def:bnqn}
Fix $\tau>0$ and distinct real numbers $\delta_0,\dots,\delta_q$, and put $\kappa=\frac12\min_{i\ne j}\abs{\delta_i-\delta_j}$. Let $x\in\R^q$. If $\nabla F(x)=0$, put $T(x)=x$. Otherwise:
\begin{enumerate}[label=(\arabic*)]
\item let $j$ be the smallest index such that $A:=\nabla^2F(x)+\delta_j\norm{\nabla F(x)}^{\tau}\id$ satisfies $\minsp(A)\ge\kappa\norm{\nabla F(x)}^\tau$;
\item let $w=\abs{A}^{-1}\nabla F(x)$; (For functions whose sublevel sets are not compact, $w$ is also normalised to have bounded length, e.g. replaced by $w/\max \{1,||w||\}$.)
\item let $\gamma$ be the largest number in $\{1,3^{-1},3^{-2},\dots\}$ such that
\begin{equation}\label{eq:armijo}
F(x-\gamma w)-F(x)\le-\tfrac{\gamma}{3}\ip{w}{\nabla F(x)} ;
\end{equation}
\item put $T(x)=x-\gamma w$.
\end{enumerate}
The BNQN sequence with initial point $x_0$ is $x_{k+1}=T(x_k)$.
\end{definition}

An index $j$ as in (1) exists: for each of the $q$ eigenvalues $\lambda$ of $\nabla^2F(x)$, the inequality $\abs{\lambda+\delta_j\norm{\nabla F(x)}^\tau}<\kappa\norm{\nabla F(x)}^\tau$ holds for at most one $j$. In (2), $w$ is obtained from the Newton-type direction $A^{-1}\nabla F(x)$ by changing the sign of its component in the negative eigenspace of $A$. Hence $\ip{w}{\nabla F(x)}>0$, and a $\gamma$ as in (3) exists. The versions in the literature differ slightly in the choice of parameters. 

The following general facts are known, for suitable parameters; see \cite{TTNNNH,T}. The values $F(x_k)$ decrease, and every cluster point of $(x_k)$ is a critical point of $F$. If $F$ is a $C^3$ Morse function, then $(x_k)$ either converges to a critical point or diverges to infinity. For $\delta_0,\dots,\delta_q$ chosen at random, the limit is not a saddle point if $x_0$ is outside a set of Lebesgue measure zero. Near a nondegenerate local minimum the rate of convergence is quadratic (for this one needs initial step size $1$ in (3), as above, and $\tau\ge1$; see \eqref{eq:rate}).

BNQN finds roots of a system $f=0$ when it is applied to $F=\frac12\norm{f}^2$. The case of one complex variable is well understood. For generic polynomials, and more generally for generic meromorphic functions, convergence to roots outside a set of measure zero (or divergence to infinity, in the non-polynomial case) follows from the general facts above; see \cite{TTNNNH,T}. For an arbitrary nonconstant meromorphic function, with no genericity assumption, it is shown in \cite{FHT} that the exceptional set is locally contained in a countable union of real analytic curves, away from the poles. For polynomials of degree $2$ an analogue of Schr\"oder's theorem holds \cite{FHTW1}. The basins of attraction, and their relation to Newton's flow and Voronoi diagrams, are explored experimentally in \cite{FHTW2}. In several variables, a particular system of two equations in two unknowns is treated in \cite{T2}. 

Our next two main results concern the behaviour of BNQN when applied to generic systems of complex polynomials with no more equations than variables. The first result concerns the case of square systems, i.e. those with the same number of equations and variables, for which the results obtained are strongest. Fix $\mathbf d=(d_1,\dots,d_n)$ with all $d_i\ge1$. Let $\PP$ be the complex vector space of maps $f=(f_1,\dots,f_n):\C^n\to\C^n$ where $f_i$ is a polynomial of degree at most $d_i$.

\begin{thmx}\label{thm:C}
There is a proper real algebraic subset $\EE\subsetneq\PP$ such that the following holds for every $f\in\PP\setminus\EE$. Let $F=\frac12\norm{f}^2$, regarded as a function on $\R^{2n}=\C^n$, and let $\tau>0$. There is a set $\Delta\subset\R^{2n+1}$ of measure zero such that, for BNQN applied to $F$ with parameters $\tau$ and distinct $\delta_0,\dots,\delta_{2n}$ with $(\delta_0,\dots,\delta_{2n})\notin\Delta$:
\begin{enumerate}[label=(\roman*)]
\item for every $z_0\in\C^n$ the sequence $(z_k)$ converges, and its limit is either a root of $f$ or a saddle point of $F$;
\item there is a set $N\subset\C^n$ of Lebesgue measure zero such that for every $z_0\in\C^n\setminus N$ the sequence $(z_k)$ converges to a root of $f$;
\item if $\tau\ge1$, the convergence to a root is quadratic.
\end{enumerate}
\end{thmx}

The general facts on BNQN reduce Theorem \ref{thm:C} to Theorem \ref{thm:A} and to the genericity of the Morse condition. These facts are recalled in Section \ref{ss:bnqn}.

The second result concerns underdetermined systems, that is systems with less equations than unknowns.  Now let $m<n$, fix $\mathbf d=(d_1,\dots,d_m)$ with all $d_i\ge1$, and let $\PP^m$ be the space of polynomial maps $f=(f_1,\dots,f_m):\C^n\to\C^m$ with $\deg f_i\le d_i$. Then $F=\frac12\norm f^2$ never has compact sublevel sets: the fibre of $f$ through a point $z$ is an analytic subset of $\C^n$ of dimension at least $n-m\ge1$, hence not compact, and it lies in $\{F\le F(z)\}$. Moreover, every root of $f$ is a degenerate critical point of $F$. So BNQN is used with the normalisation of $w$ mentioned after Definition \ref{def:bnqn}, the sequence may be unbounded, and we make no statement about the rate of convergence.

\begin{thmx}\label{thm:D}
Let $m<n$. There is a proper real algebraic subset $\EE'\subsetneq\PP^m$ such that the following holds for every $f\in\PP^m\setminus\EE'$. Let $F=\frac12\norm f^2$, regarded as a function on $\R^{2n}=\C^n$. Then every local minimum of $F$ is a root of $f$. Moreover, let $\tau>0$. There is a set $\Delta\subset\R^{2n+1}$ of measure zero such that, for BNQN applied to $F$ with parameters $\tau$ and distinct $\delta_0,\dots,\delta_{2n}$ with $(\delta_0,\dots,\delta_{2n})\notin\Delta$:
\begin{enumerate}[label=(\roman*)]
\item for every $z_0\in\C^n$, every cluster point of $(z_k)$ is either a root of $f$ or a saddle point of $F$, and in the second case $(z_k)$ converges to it;
\item there is a set $N\subset\C^n$ of Lebesgue measure zero such that for every $z_0\in\C^n\setminus N$, every cluster point of $(z_k)$ is a root of $f$.
\end{enumerate}
\end{thmx}

Theorem \ref{thm:D} follows from Theorems \ref{thm:A} and \ref{thm:B}, the genericity result Proposition \ref{prop:genericnonroot}, and the general facts on BNQN; see Section \ref{ss:proofD}.

BNQN is so far the only known Newton-type method which satisfies all the $3$ properties (i)-(iii) in Theorem  \ref{thm:C} for square systems. For underdetermined systems, a common approach is to add some generic affine equations to reduce to the case of a square matrix. Theorem \ref{thm:D} illustrates that by using a method with strong convergence guarantees while very flexible as BNQN, we can work directly with the original system instead of this extra step. 

Study of certification methods for roots of  overdetermined systems (where there are more equations than unknowns), which is outside the scope of the above results, is pursued in \cite{HLPT}. 

\subsection{Plan of the paper and Acknowledgements} 

In Section 2, some preliminary results on the gradient and Hessian matrix of the function $F=||f||^2/2$ are presented. In Section 3, we prove Theorems \ref{thm:A},  \ref{thm:B}, \ref{thm:C} and \ref{thm:D}. We also present some further results (extensions of the results to the analytic setting) and examples to illustrate the sharpness of the results. 

The author acknowledges the help of Claude in Theorem A and B, and the writing of the paper. Some of the results also have companion numerical checks by Python code. The author has instructed the work, then  checked and made sure that the results and arguments are correct and properly written and credited. The author thanks Cinzia Bisi,  John Erik Forn\ae ss,  Jonathan Hauenstein, Mi Hu,  Jordy Lopez Garcia, Tien-Son Pham and Takayuki Watanabe for inspiring discussions. 
\section{Preliminaries}
\subsection{Complex and real systems}\label{ss:realcomplex}
We identify $\C^k$ with $\R^{2k}$ by $z=x+iy\leftrightarrow(x,y)$, for every $k$. On $\C^k$ we use the Hermitian product $\ip{u}{v}=\sum_j u_j\overline{v_j}$ and the Euclidean product $\rip{u}{v}=\re\ip uv$, which define the same norm. Let $\Omega\subset\C^n$ be open and let $f:\Omega\to\C^m$ be holomorphic, where $m\le n$; the square case is $m=n$. The system $f=0$ of $m$ complex equations in $n$ complex unknowns is equivalent to the system $f^{\R}=0$ of $2m$ real equations in $2n$ real unknowns, where
\[ f^{\R}(x,y)=\bigl(\re f(x+iy),\,\im f(x+iy)\bigr)\in\R^{2m}, \]
and $\norm{f^{\R}}=\norm f$. If $f$ is polynomial, so is $f^{\R}$. Writing $Df=P+iQ$ with $P,Q$ real $m\times n$ matrices, the Cauchy--Riemann equations give the real $2m\times2n$ matrix
\[ Df^{\R}=\begin{pmatrix}P&-Q\\Q&P\end{pmatrix}. \]
Under the identification above, $Df^{\R}(z)$ is the complex matrix $Df(z)$ regarded as an $\R$-linear map $\R^{2n}\to\R^{2m}$. Hence $\operatorname{rank}_\R Df^{\R}(z)=2\operatorname{rank}_\C Df(z)$, and $\ker Df^{\R}(z)$ is the complex subspace $\ker Df(z)$, of real dimension $2\dim_\C\ker Df(z)$. In the square case, $\det Df^{\R}=\abs{\det Df}^2$, so a root of $f$ is nondegenerate (that is, $Df$ is invertible there) if and only if it is a nondegenerate root of $f^{\R}$. For $m<n$, $Df(z)$ is never injective; the zero set of $f$ near a root $z$ with $\operatorname{rank}Df(z)=m$ is a complex submanifold of dimension $n-m$.

The special feature of real systems arising in this way is that multiplication by $i$ acts on tangent vectors, both in $\C^n$ and in $\C^m$, and $Df(z)(iv)=i\,Df(z)v$. This is what is used in the proofs of Theorems \ref{thm:A} and \ref{thm:B}.

\subsection{Gradient and Hessian}\label{ss:hessian}
In this subsection $f:\Omega\to\C^m$ is holomorphic, as in Section \ref{ss:realcomplex}; the formulas below hold for every $m\ge1$, also for $m>n$. Put $g=\norm f^2$ and $F=\frac12g$. The functions $F$ and $g$ have the same critical points, and their Hessians differ by the factor $2$. Let $Df(z)^*$ be the conjugate transpose of the $m\times n$ matrix $Df(z)$, and let $D^2f(z)$ be the second complex derivative, a symmetric $\C$-bilinear map $\C^n\times\C^n\to\C^m$.

The following formulas are elementary, and are the complex version of the classical formulas for nonlinear least squares problems. We include a proof for completeness.

\begin{lemma}\label{lem:hess}
For $z\in\Omega$ and $v,w\in\C^n$,
\begin{align}
\nabla F(z)&=Df(z)^*f(z),\label{eq:grad}\\
\nabla^2F(z)(v,w)&=\rip{Df(z)v}{Df(z)w}+\rip{D^2f(z)(v,w)}{f(z)}.\label{eq:hess}
\end{align}
In terms of $S(z)=\sum_{k=1}^m\overline{f_k(z)}\,D^2f_k(z)$, a complex symmetric $n\times n$ matrix, the Hessian is the $\R$-linear map
\begin{equation}\label{eq:hessmap}
\nabla^2F(z)\,w=Df(z)^*Df(z)\,w+\overline{S(z)\,w}.
\end{equation}
\end{lemma}
\begin{proof}
Write $F=\frac12f^*f=\frac12\ip ff$, where $f^*=\overline f^{\,T}$. For $v\in\C^n$ let $\partial_v$ be the derivative in the real direction $v$, that is, $\partial_vh(z)=\frac{d}{dt}\big|_{t=0}h(z+tv)$ with $t\in\R$. Since $f$ is holomorphic, the chain rule gives
\begin{equation}\label{eq:dirder}
\partial_vf(z)=Df(z)v,\qquad \partial_w\bigl(Df(z)v\bigr)=D^2f(z)(v,w).
\end{equation}
Let $u_1,u_2:\Omega\to\C^m$ be smooth maps, and let $(u_1)_k,(u_2)_k$ be their coordinates. As $t$ is real, $\partial_v$ commutes with complex conjugation, so the Leibniz rule applied to $\ip{u_1}{u_2}=\sum_k(u_1)_k\overline{(u_2)_k}$ gives $\partial_v\ip{u_1}{u_2}=\ip{\partial_vu_1}{u_2}+\ip{u_1}{\partial_vu_2}$. Taking real parts,
\begin{equation}\label{eq:leibniz}
\partial_v\rip{u_1}{u_2}=\rip{\partial_vu_1}{u_2}+\rip{u_1}{\partial_vu_2}.
\end{equation}

\emph{First derivative.} Since $\ip ff$ is real, $F=\frac12\rip ff$. By \eqref{eq:leibniz}, the symmetry of $\rip\cdot\cdot$, and \eqref{eq:dirder},
\begin{equation}\label{eq:firstder}
\partial_vF(z)=\tfrac12\bigl(\rip{\partial_vf}{f}+\rip{f}{\partial_vf}\bigr)=\rip{\partial_vf}{f}=\rip{Df(z)v}{f(z)}.
\end{equation}
By the definition of the conjugate transpose, the right-hand side equals $\rip{v}{Df(z)^*f(z)}$. The gradient is the unique vector with $\partial_vF(z)=\rip{v}{\nabla F(z)}$ for all $v\in\C^n$, so \eqref{eq:grad} follows.

\emph{Second derivative.} By definition $\nabla^2F(z)(v,w)=\partial_w\partial_vF(z)$ for constant vectors $v$ and $w$. We apply \eqref{eq:leibniz}, in the direction $w$, to the two maps $z\mapsto Df(z)v$ and $z\mapsto f(z)$ in \eqref{eq:firstder}. By \eqref{eq:dirder},
\begin{align*}
\nabla^2F(z)(v,w)&=\rip{\partial_w(Df(z)v)}{f(z)}+\rip{Df(z)v}{\partial_wf(z)}\\
&=\rip{D^2f(z)(v,w)}{f(z)}+\rip{Df(z)v}{Df(z)w},
\end{align*}
which is \eqref{eq:hess}.

\emph{The Hessian as a linear map.} We have $\ip{Df(z)v}{Df(z)w}=\ip{v}{Df(z)^*Df(z)w}$. Regarding $D^2f_k(z)$ as the symmetric matrix of second derivatives of $f_k$, we also have
\[ \ip{D^2f(z)(v,w)}{f(z)}=\sum_{k=1}^m\overline{f_k(z)}\,v^TD^2f_k(z)w=v^TS(z)w=\ip{v}{\overline{S(z)w}}. \]
Taking real parts and adding, \eqref{eq:hess} becomes $\nabla^2F(z)(v,w)=\rip{v}{Df(z)^*Df(z)w+\overline{S(z)w}}$, which is \eqref{eq:hessmap}.
\end{proof}

The next lemma describes how the two terms in \eqref{eq:hess} behave under multiplication by $i$. For $z\in\Omega$ and $v\in\C^n$ write $Q_z(v)=\nabla^2F(z)(v,v)$.

\begin{lemma}\label{lem:rotation}
Let $z\in\Omega$. For $v,w\in\C^n$ put
\[ Q'_z(v,w)=\rip{Df(z)v}{Df(z)w},\qquad Q''_z(v,w)=\rip{D^2f(z)(v,w)}{f(z)}, \]
so that $\nabla^2F(z)=Q'_z+Q''_z$ by \eqref{eq:hess}. Then, for all $v,w\in\C^n$,
\begin{equation}\label{eq:rotation}
Q'_z(iv,iw)=Q'_z(v,w),\qquad Q''_z(iv,iw)=-Q''_z(v,w).
\end{equation}
Consequently,
\begin{align}
Q_z(v)+Q_z(iv)&=2\norm{Df(z)v}^2\ge0&&\text{for all }v\in\C^n,\label{eq:sum}\\
Q_z(iv)&=-Q_z(v)&&\text{for all }v\in\ker Df(z).\label{eq:flip}
\end{align}
\end{lemma}
\begin{proof}
Since $f$ is holomorphic, $Df(z)$ is $\C$-linear, so $Df(z)(iv)=i\,Df(z)v$. For $u_1,u_2\in\C^n$ we have $\ip{iu_1}{iu_2}=i\,\overline{i}\,\ip{u_1}{u_2}=\ip{u_1}{u_2}$, and hence $\rip{iu_1}{iu_2}=\rip{u_1}{u_2}$. Taking $u_1=Df(z)v$ and $u_2=Df(z)w$ gives
\[ Q'_z(iv,iw)=\rip{i\,Df(z)v}{i\,Df(z)w}=Q'_z(v,w). \]

Similarly, the $k$-th coordinate of $D^2f(z)(v,w)$ is $\sum_{j_1,j_2=1}^n\frac{\partial^2f_k}{\partial z_{j_1}\partial z_{j_2}}(z)\,v_{j_1}w_{j_2}$, which is $\C$-linear in $v$ and in $w$ separately. So $D^2f(z)(iv,iw)=i^2D^2f(z)(v,w)=-D^2f(z)(v,w)$. The vector $f(z)$ does not depend on $v$ and $w$, and $\rip{\cdot}{\cdot}$ is $\R$-bilinear. Therefore
\[ Q''_z(iv,iw)=\rip{-D^2f(z)(v,w)}{f(z)}=-Q''_z(v,w). \]
This proves \eqref{eq:rotation}.

Now take $w=v$. By \eqref{eq:rotation},
\[ Q_z(v)=Q'_z(v,v)+Q''_z(v,v),\qquad Q_z(iv)=Q'_z(v,v)-Q''_z(v,v). \]
Adding these equalities, and using $Q'_z(v,v)=\norm{Df(z)v}^2$, we obtain \eqref{eq:sum}. If $v\in\ker Df(z)$, then $Q'_z(v,v)=0$, so $Q_z(v)=Q''_z(v,v)$ and $Q_z(iv)=-Q''_z(v,v)$, which gives \eqref{eq:flip}.
\end{proof}

\begin{corollary}\label{cor:roots}
Let $f(z)=0$. Then $\nabla^2F(z)=Df(z)^*Df(z)$. If $m=n$, it is nondegenerate if and only if $Df(z)$ is invertible, and in that case it is positive definite.
\end{corollary}
In particular, condition (c) in the introduction implies condition (b).

\subsection{Genericity}\label{ss:generic}
This subsection contains two genericity results. Proposition \ref{prop:generic} concerns square systems: for generic $f$, the function $F=\frac12\norm f^2$ has compact sublevel sets, is a Morse function and has only finitely many critical points. It is used for Theorem \ref{thm:C}, and it is a version of \cite[Theorem 1]{SS}. Proposition \ref{prop:genericnonroot} concerns maps $f:\C^n\to\C^m$ for any $m$: for generic $f$, every critical point of $F$ which is not a root of $f$ is nondegenerate. It is used for Theorem \ref{thm:D}. Both proofs use Sard's theorem. Both results are extended to holomorphic maps in Section \ref{ss:entire}.

\begin{proposition}\label{prop:generic}
There is a proper real algebraic subset $\EE\subsetneq\PP$ such that for all $f\in\PP\setminus\EE$ the function $F=\frac12\norm f^2$ on $\C^n$ has compact sublevel sets, is a Morse function, and has only finitely many critical points.
\end{proposition}
\begin{proof}
\emph{Compact sublevel sets.} Let $f_i^{\rm top}$ be the homogeneous part of degree $d_i$ of $f_i$. Let $\EE_1$ be the set of $f\in\PP$ for which $f_1^{\rm top},\dots,f_n^{\rm top}$ have a common zero in $\C^n\setminus\{0\}$. By elimination theory $\EE_1$ is an algebraic subset, and it is proper since it does not contain $(z_1^{d_1},\dots,z_n^{d_n})$. If $f\notin\EE_1$, then by compactness of the unit sphere there is $c>0$ such that every unit vector $\omega$ satisfies $\abs{f_i^{\rm top}(\omega)}\ge c$ for some $i$. Hence, for some constant $C$ and all $R\ge1$, $\abs{f_i(R\omega)}\ge cR^{d_i}-CR^{d_i-1}$ for that $i$. As $d_i\ge1$, it follows that $\norm{f(z)}\to\infty$ as $\norm z\to\infty$.

\emph{Morse property.} Let $\EE_2$ be the set of $f\in\PP$ for which $F$ has a degenerate critical point. We claim that $\EE_2$ has measure zero. Let $\pi:\PP\times\C^n\to\PP$ be the projection.

First consider critical points which are roots. The derivative of the map $(f,z)\mapsto f(z)$ in the direction $(u,v)$ is $u(z)+Df(z)v$. Taking $u$ constant we see that this map is a submersion, so $Z=\{(f,z):f(z)=0\}$ is a manifold. The differential of $\pi|_Z$ at $(f,z)$ is surjective if and only if for each $u\in\PP$ there is $v$ with $Df(z)v=-u(z)$, that is, if and only if $Df(z)$ is invertible. By Sard's theorem, for $f$ outside a set of measure zero all roots of $f$ are nondegenerate, and by Corollary \ref{cor:roots} they are nondegenerate critical points of $F$.

Next consider the open set $\mathcal W=\{(f,z):f(z)\ne0\}$ and the map $\Phi:\mathcal W\to\C^n$, $\Phi(f,z)=Df(z)^*f(z)=\nabla F(z)$. Given $(f,z)\in\mathcal W$ and $b\in\C^n$, let $B=\norm{f(z)}^{-2}f(z)b^*$ and $u(\zeta)=B(\zeta-z)$. Then $u\in\PP$ because all $d_i\ge1$, and since $u(z)=0$ and $Du(z)=B$, the derivative of $\Phi$ in the direction $(u,0)$ is $B^*f(z)=b$. So $\Phi$ is a submersion and $M=\Phi^{-1}(0)$ is a manifold. The differential of $\pi|_M$ at $(f,z)$ is surjective if and only if the image of $\partial_f\Phi$ is contained in the image of $\partial_z\Phi$. As these images together span $\C^n$, this holds if and only if $\partial_z\Phi=\nabla^2F(z)$ is invertible. By Sard's theorem, for $f$ outside a set of measure zero all critical points of $F$ with $f(z)\neq0$ are nondegenerate. This proves the claim. (A detailed version of this argument, for any number of equations, is the proof of Proposition \ref{prop:genericnonroot} below.)

The set $\EE_2$ is the projection to $\PP$ of the real algebraic set $\{(f,z):\nabla F(z)=0,\ \det\nabla^2F(z)=0\}$. So it is semialgebraic by the Tarski--Seidenberg theorem \cite[Section 2.2]{BCR}. A semialgebraic set of measure zero has dimension less than $\dim_{\R}\PP$, and hence its Zariski closure, which has the same dimension \cite[Section 2.8]{BCR}, $\overline{\EE_2}$ is a proper real algebraic subset. Put $\EE=\EE_1\cup\overline{\EE_2}$.

\emph{Finiteness.} If $f\notin\EE$, the critical points of $F$ are isolated and form a real algebraic set. Such a set has finitely many connected components, so it is finite.
\end{proof}

The part of this proof which concerns critical points that are not roots does not use $m=n$. Let $m\ge1$, let $\mathbf d=(d_1,\dots,d_m)$ with all $d_i\ge1$, and let $\PP^m$ be the space of polynomial maps $f=(f_1,\dots,f_m):\C^n\to\C^m$ with $\deg f_i\le d_i$.

\begin{proposition}\label{prop:genericnonroot}
There is a proper real algebraic subset $\EE'\subsetneq\PP^m$ such that for every $f\in\PP^m\setminus\EE'$, every critical point $\theta$ of $F=\frac12\norm f^2$ with $f(\theta)\ne0$ is nondegenerate.
\end{proposition}
\begin{proof}
\emph{Setting and dimensions.} The space $\PP^m$ is a complex vector space of dimension $N_m=\sum_{i=1}^m\binom{n+d_i}{n}$, the number of coefficients, so $\dim_\R\PP^m=2N_m$. We regard $\PP^m\times\C^n$ as a real vector space of dimension $2N_m+2n$, and we let
\[ \mathcal W=\{(f,z)\in\PP^m\times\C^n:\ f(z)\ne0\}, \]
an open subset, and
\[ \Phi:\mathcal W\to\C^n,\qquad \Phi(f,z)=Df(z)^*f(z). \]
Here $f(z)\in\C^m$, $Df(z)$ is the complex $m\times n$ matrix of first derivatives, and $Df(z)^*$ is its conjugate transpose, an $n\times m$ matrix, so $\Phi(f,z)\in\C^n$, a real vector space of dimension $2n$. The entries of $f(z)$ and $Df(z)$ are polynomials in the coefficients of $f$ and in $z$, so $\Phi$ is a polynomial map in the real coordinates of $(f,z)$, in particular smooth. By \eqref{eq:grad}, applied to the map $f$, $\Phi(f,z)=\nabla F_f(z)$, where $F_f=\frac12\norm f^2$. So for fixed $f$, the points $z$ with $(f,z)\in\Phi^{-1}(0)$ are exactly the critical points of $F_f$ at which $f$ does not vanish.

\emph{The derivative of $\Phi$.} Let $(f,z)\in\mathcal W$ and let $(u,v)\in\PP^m\times\C^n$ be a tangent vector; since $\PP^m\times\C^n$ is a vector space, its tangent space at every point is $\PP^m\times\C^n$ itself. Since $\Phi$ is smooth, its derivative is the sum of its two partial derivatives,
\[ D\Phi(f,z)(u,v)=\partial_f\Phi(f,z)\,u+\partial_z\Phi(f,z)\,v, \]
where $\partial_f\Phi(f,z)\,u=\frac{d}{dt}\big|_{t=0}\Phi(f+tu,z)$ and $\partial_z\Phi(f,z)\,v=\frac{d}{ds}\big|_{s=0}\Phi(f,z+sv)$, with independent real parameters $t$ and $s$. We compute the two partial derivatives separately. Taking the conjugate transpose is $\R$-linear, so it commutes with $d/dt$ and $d/ds$, and we use the product rule.

\emph{Variation of $f$.} For real $t$, $(f+tu)(z)=f(z)+t\,u(z)$ and $D(f+tu)(z)=Df(z)+t\,Du(z)$. Hence $\Phi(f+tu,z)=\bigl(Df(z)+t\,Du(z)\bigr)^*\bigl(f(z)+t\,u(z)\bigr)$ is a polynomial of degree $2$ in $t$, and
\[ \partial_f\Phi(f,z)\,u=Du(z)^*f(z)+Df(z)^*u(z). \]

\emph{Variation of $z$.} For real $s$,
\[ \frac{d}{ds}\Big|_{s=0}f(z+sv)=Df(z)v\in\C^m,\qquad \frac{d}{ds}\Big|_{s=0}Df(z+sv)=D^2f(z)(v,\cdot), \]
where $D^2f(z)(v,\cdot)$ denotes the complex $m\times n$ matrix $w\mapsto D^2f(z)(v,w)$. Hence
\[ \partial_z\Phi(f,z)\,v=\bigl(D^2f(z)(v,\cdot)\bigr)^*f(z)+Df(z)^*Df(z)\,v. \]
Together,
\begin{equation}\label{eq:dPhi}
D\Phi(f,z)(u,v)=\underbrace{Du(z)^*f(z)+Df(z)^*u(z)}_{=\,\partial_f\Phi(f,z)\,u}\;+\;\underbrace{\bigl(D^2f(z)(v,\cdot)\bigr)^*f(z)+Df(z)^*Df(z)\,v}_{=\,\partial_z\Phi(f,z)\,v}.
\end{equation}
Here $\partial_f\Phi(f,z):\PP^m\to\C^n$ is $\R$-linear, from a space of real dimension $2N_m$ to one of real dimension $2n$, and $\partial_z\Phi(f,z):\C^n\to\C^n$ is $\R$-linear, between spaces of real dimension $2n$. The matrix $D^2f(z)(v,\cdot)$ has entries $\sum_{l}\partial_k\partial_lf_i(z)\,v_l$ ($1\le i\le m$, $1\le k\le n$), so the $k$-th entry of $(D^2f(z)(v,\cdot))^*f(z)\in\C^n$ is
\[ \sum_{i=1}^m\sum_{l=1}^n\overline{\partial_k\partial_lf_i(z)\,v_l}\,f_i(z)=\overline{\sum_{l=1}^n\Bigl(\sum_{i=1}^m\overline{f_i(z)}\,\partial_k\partial_lf_i(z)\Bigr)v_l}=\overline{(S(z)v)_k}, \]
with $S(z)$ as in Lemma \ref{lem:hess}. So by \eqref{eq:hessmap},
\[ \partial_z\Phi(f,z)=\nabla^2F_f(z), \]
the Hessian of $F_f$ at $z$, regarded as an $\R$-linear map of $\C^n$.

\emph{$\partial_f\Phi$ is onto.} Fix $(f,z)\in\mathcal W$, put $w=f(z)\in\C^m\setminus\{0\}$, and let $b\in\C^n$ be arbitrary. Let
\[ B=\norm w^{-2}\,w\,b^*, \]
a constant complex $m\times n$ matrix (its entries $B_{ik}=w_i\overline{b_k}/\norm w^2$ are numbers, determined by the fixed point $(f,z)$ and by $b$). Here is where the assumption that $f(z)\not= 0$ is utilised. 

Let $u\in\PP^m$ be the affine map
\[ u(\zeta)=B(\zeta-z),\qquad\zeta\in\C^n, \]
where $z$ is the fixed point above. Each component $u_i(\zeta)=\sum_kB_{ik}(\zeta_k-z_k)$ has degree at most $1\le d_i$, so indeed $u\in\PP^m$ (note that $u$ is an affine map in the variable $\zeta$). Moreover $u(z)=0$ and $Du(\zeta)=B$ for all $\zeta$. Substituting $(u,0)$ in \eqref{eq:dPhi} gives
\[ \partial_f\Phi(f,z)\,u=B^*w+Df(z)^*\cdot0=\norm w^{-2}\,b\,(w^*w)=b. \]
So $\partial_f\Phi(f,z)$ is onto $\C^n$, and hence so is $D\Phi(f,z)$.

\emph{The manifold $M$.} By the previous step, $0$ is a regular value of $\Phi$. So $M=\Phi^{-1}(0)$ is a smooth submanifold of $\mathcal W$ of real dimension $(2N_m+2n)-2n=2N_m=\dim_\R\PP^m$, with tangent space $T_{(f,z)}M=\ker D\Phi(f,z)$. Let $\pi:M\to\PP^m$, $\pi(f,z)=f$, a smooth map between manifolds of the same real dimension $2N_m$, with $d\pi(f,z)(u,v)=u$. Here $(u,v)\in T_{(f,z)}M$, hence satisfies $\partial _f\Phi (f,z)u+\partial _z\Phi (f,z)v=0$. 

\emph{Regular points of $\pi$.} Let $(f,z)\in M$. We claim that $d\pi(f,z)$ is onto if and only if $\partial_z\Phi(f,z)$ is invertible. If $\partial_z\Phi(f,z)$ is invertible and $u\in\PP^m$, put $v=-\partial_z\Phi(f,z)^{-1}\partial_f\Phi(f,z)u$. Then $(u,v)\in\ker D\Phi(f,z)=T_{(f,z)}M$ and $d\pi(f,z)(u,v)=u$. Conversely, let $d\pi(f,z)$ be onto and let $b\in\C^n$. Choose $u$ with $\partial_f\Phi(f,z)u=-b$, which is possible since $\partial_f\Phi(f,z)$ is onto. Then there exists $v$ such that $(u,v)\in T_{(f,z)}M$  and $d\pi(f,z)(u,v)=u$ (because we assume that $d\pi(f,z)$ is onto).  Then $\partial_f\Phi(f,z)u+\partial_z\Phi(f,z)v=0$, that is, $\partial_z\Phi(f,z)v=b$. So $\partial_z\Phi(f,z)$ is onto, hence invertible, being an $\R$-linear map of the $2n$-dimensional space $\C^n$. Since $\partial_z\Phi(f,z)=\nabla^2F_f(z)$, we conclude: $(f,z)$ is a regular point of $\pi$ if and only if $z$ is a nondegenerate critical point of $F_f$.

\emph{Sard's theorem.} By Sard's theorem, the set $\EE_3\subset\PP^m$ of critical values of $\pi$ has measure zero. Let $f\notin\EE_3$, and let $z$ be a critical point of $F_f$ with $f(z)\ne0$. Then $(f,z)\in M$, and $(f,z)$ is a regular point of $\pi$ since $f=\pi(f,z)$ is not a critical value. So $z$ is nondegenerate.

\emph{Algebraic exceptional set.} By the above, $\EE_3$ is the projection to $\PP^m$ of the semialgebraic set $\{(f,z):f(z)\ne0,\ \nabla F_f(z)=0,\ \det\nabla^2F_f(z)=0\}$, so it is semialgebraic by the Tarski--Seidenberg theorem \cite[Section 2.2]{BCR}. Being of measure zero, it has dimension less than $\dim_\R\PP^m$, so its Zariski closure $\EE'$, which has the same dimension \cite[Section 2.8]{BCR}, is a proper real algebraic subset.
\end{proof}

\begin{remark}
For $m<n$, Proposition \ref{prop:genericnonroot}  cannot be extended to roots: at a root $z$ we have $\nabla^2F(z)=Df(z)^*Df(z)$ by Corollary \ref{cor:roots}, of real rank at most $2m<2n$, so every root is a degenerate critical point of $F$.

A different proof method for these propositions, which provides also some explicit regular points, is given in \cite{HLPT}.
\end{remark}

\section{Proofs, Examples and Extensions}
\subsection{Proof of Theorem \ref{thm:A}}
The proof uses two facts from linear algebra. The first one is the main step. For $K=\C^n$ its main point, the symmetry of the eigenvalues, is known. If $S=B+iC$ is a complex symmetric matrix, with $B,C$ real, then the real quadratic form $v\mapsto\re(v^TSv)$ on $\C^n=\R^{2n}$ is represented by the real symmetric matrix $\left(\begin{smallmatrix}B&-C\\-C&-B\end{smallmatrix}\right)$, and multiplication by $i$ maps its eigenvectors with eigenvalue $\lambda$ to eigenvectors with eigenvalue $-\lambda$. This is shown, by the same argument as in Steps 2 and 3 below, in \cite[footnote 6, p.~716]{AF}. We give a direct proof in the form needed here.

\begin{lemma}\label{lem:subspace}
Let $K\subset\C^n$ be a complex subspace with $\dim_\C K=r$, regarded as a real vector space of dimension $2r$. Let $q:K\to\R$ be a real quadratic form such that
\begin{equation}\label{eq:qflip}
q(iv)=-q(v)\qquad\text{for all }v\in K.
\end{equation}
Then there are an integer $p$ with $0\le p\le r$ and a decomposition $K=K^+\oplus K^0\oplus K^-$ into real subspaces, orthogonal with respect to $\rip{\cdot}{\cdot}$, such that
\[ \dim_\R K^+=\dim_\R K^-=p,\qquad \dim_\R K^0=2r-2p, \]
and $q>0$ on $K^+\setminus\{0\}$, $q=0$ on $K^0$, $q<0$ on $K^-\setminus\{0\}$. Moreover, $V:=K^0\oplus K^-$ is a real subspace of $K$ such that
\[ \dim_\R V=2r-p\ge r\qquad\text{and}\qquad q\le0\ \text{ on }V. \]
\end{lemma}
\begin{proof}
\emph{Step 1: the bilinear form $b$ and the linear map $M$.} Since $q$ is a real quadratic form, there is a symmetric $\R$-bilinear form $b:K\times K\to\R$ with $q(v)=b(v,v)$ for all $v\in K$. Expanding $q(v\pm w)=q(v)\pm2b(v,w)+q(w)$, we obtain
\begin{equation}\label{eq:polar}
b(v,w)=\tfrac14\bigl(q(v+w)-q(v-w)\bigr),
\end{equation}
so $b$ is determined by $q$. For fixed $v\in K$, the map $w\mapsto b(v,w)$ is an $\R$-linear function on $K$. So there is a unique vector $Mv\in K$ such that
\[ b(v,w)=\rip{Mv}{w}\qquad\text{for all }w\in K. \]
As $b$ is $\R$-linear in $v$, uniqueness shows that $M:K\to K$ is $\R$-linear. Moreover $M$ is symmetric with respect to $\rip{\cdot}{\cdot}$: for all $v,w\in K$,
\[ \rip{Mv}{w}=b(v,w)=b(w,v)=\rip{Mw}{v}=\rip{v}{Mw}, \]
where we used the definition of $M$, the symmetry of $b$, again the definition of $M$, and the symmetry of the real Euclidean product.

\emph{Step 2: $M$ anticommutes with multiplication by $i$.} Let $J:K\to K$, $Jv=iv$. This is well defined because $K$ is a complex subspace. It is $\R$-linear and bijective, with inverse $-J$, and $\rip{Jv}{Jw}=\rip vw$. Applying \eqref{eq:qflip} to $v+w$ and $v-w$, we get $b(Jv,Jw)=-b(v,w)$ from \eqref{eq:polar}. Hence, for all $v,w\in K$,
\[ \rip{MJv}{Jw}=b(Jv,Jw)=-b(v,w)=-\rip{Mv}{w}=-\rip{JMv}{Jw}. \]
Since $J$ is surjective, it follows that $MJ=-JM$.

\emph{Step 3: the eigenspaces of $M$.} For $\lambda\in\R$ let $K_\lambda=\{v\in K:Mv=\lambda v\}$. If $v\in K_\lambda$, then $MJv=-JMv=-\lambda Jv$, so $Jv\in K_{-\lambda}$. Thus $J(K_\lambda)\subset K_{-\lambda}$, and in the same way $J(K_{-\lambda})\subset K_\lambda$. As $J$ is injective, we conclude that
\[ \dim_\R K_\lambda=\dim_\R K_{-\lambda}\qquad\text{for all }\lambda\in\R. \]

\emph{Step 4: the decomposition.} Since $M$ is symmetric, the spectral theorem shows that all its eigenvalues are real, that it has no generalised eigenvectors other than eigenvectors, and that $K$ is the orthogonal direct sum of the eigenspaces $K_\lambda$. Hence, if $v=\sum_\lambda v_\lambda$ with $v_\lambda\in K_\lambda$, then
\begin{equation}\label{eq:diag}
q(v)=\rip{Mv}{v}=\sum_\lambda\lambda\norm{v_\lambda}^2.
\end{equation}
Put
\[ K^+=\bigoplus_{\lambda>0}K_\lambda,\qquad K^0=K_0=\ker M,\qquad K^-=\bigoplus_{\lambda<0}K_\lambda. \]
Then $K=K^+\oplus K^0\oplus K^-$ is an orthogonal decomposition. By Step 3, $K^+$ and $K^-$ have the same real dimension, which we denote by $p$. Since $2r=\dim_\R K=2p+\dim_\R K^0$, we get $\dim_\R K^0=2r-2p$, and in particular $p\le r$. The stated signs of $q$ on $K^+$, $K^0$ and $K^-$ follow from \eqref{eq:diag}.

\emph{Step 5: the subspace $V$.} Let $V=K^0\oplus K^-$. Then
\[ \dim_\R V=(2r-2p)+p=2r-p\ge r, \]
because $p\le r$. If $v\in V$, then only eigenvalues $\lambda\le0$ occur in \eqref{eq:diag}, so $q(v)\le0$.
\end{proof}

The second fact compares a subspace on which a quadratic form is nonpositive with the eigenvalues of the form on the whole space. The subspace is not assumed to be invariant. This is a standard consequence of the Courant--Fischer theorem \cite[Theorem 4.2.6]{HJ}; we include the short proof.

Let $L$ be a symmetric linear map of $\R^q$ with $\det L\ne0$, and let $Q(v)=\rip{Lv}{v}$. Let $E^+$ (respectively $E^-$) be the sum of the eigenspaces of $L$ for the positive (respectively negative) eigenvalues. By the spectral theorem, $\R^q=E^+\oplus E^-$ is an orthogonal decomposition, $Q>0$ on $E^+\setminus\{0\}$, $Q<0$ on $E^-\setminus\{0\}$, and $\dim E^-$ is the number of negative eigenvalues of $L$, counted with multiplicity.

\begin{lemma}\label{lem:compare}
Let $V\subset\R^q$ be a real subspace, not necessarily with $L(V)\subset V$, such that $Q\le0$ on $V$. Then $\dim V\le\dim E^-$.
\end{lemma}
\begin{proof}
Let $P:\R^q\to E^-$ be the orthogonal projection, whose kernel is $E^+$. If $v\in V$ and $Pv=0$, then $v\in E^+$ and $Q(v)\le0$. As $Q>0$ on $E^+\setminus\{0\}$, this implies that $v=0$. Hence $P|_V:V\to E^-$ is injective, and $\dim V\le\dim E^-$.
\end{proof}

We now prove Theorem \ref{thm:A}. It is equivalent to consider $F=\frac12\norm f^2$. By \eqref{eq:grad}, $Df(\theta)^*f(\theta)=0$. So the nonzero vector $f(\theta)$ lies in $\ker Df(\theta)^*=(\operatorname{im}Df(\theta))^\perp$. Hence $\operatorname{rank}Df(\theta)\le m-1$, and $\dim_\C\ker Df(\theta)=n-\operatorname{rank}Df(\theta)\ge n-m+1$. Thus $K:=\ker Df(\theta)$ has complex dimension $r\ge1$.

Let $Q=Q_\theta$, that is, $Q(v)=\nabla^2F(\theta)(v,v)$ for $v\in\C^n=\R^{2n}$. Let $L$ be the symmetric linear map of $\R^{2n}$ which represents $\nabla^2F(\theta)$, so that
\[ \nabla^2F(\theta)(v,w)=\rip{Lv}{w},\qquad Q(v)=\rip{Lv}{v}. \]
Since $\norm f^2=2F$, the Hessian of $\norm f^2$ at $\theta$ is $2\nabla^2F(\theta)$. It is represented by $2L$, and its relation to $Q$ is
\begin{equation}\label{eq:hessQ}
\nabla^2\bigl(\norm f^2\bigr)(\theta)(v,v)=2\,Q(v)\qquad\text{for all }v\in\R^{2n}.
\end{equation}

Choose $0\ne v\in K$. Then $iv\neq0$, and $Q(iv)=-Q(v)$ by \eqref{eq:flip}. So there is $u\in\{v,iv\}$ with $u\neq0$ and $Q(u)\le0$. By \eqref{eq:hessQ}, the Hessian of $\norm f^2$ at $\theta$ takes the value $2Q(u)\le0$ at $(u,u)$, so it is not positive definite. This proves the first part of the theorem.

For the second part, assume, as in the statement of the theorem, that the Hessian of $\norm f^2$ at $\theta$ is nondegenerate. We check that $Q$ is then nondegenerate. By assumption $\det(2L)=2^{2n}\det L\ne0$, so $\det L\neq0$. This means that the quadratic form $Q$, whose associated symmetric bilinear form is $\nabla^2F(\theta)$, is nondegenerate. Moreover, the eigenvalues of $2L$ are twice those of $L$, so both maps have the same number $\iota$ of negative eigenvalues, counted with multiplicity.

Let $\R^{2n}=E^+\oplus E^-$ be the decomposition into the sums of the eigenspaces of $L$ for the positive and negative eigenvalues, as above. Then $\iota=\dim E^-$.

\emph{Lower bound.} The kernel $K=\ker Df(\theta)$ is a complex subspace of $\C^n$ of complex dimension $r$, and by \eqref{eq:flip} the quadratic form $q=Q|_K$ satisfies \eqref{eq:qflip}. Its symmetric bilinear form $b$ is the restriction of $\nabla^2F(\theta)$ to $K\times K$. By \eqref{eq:hess} and $Df(\theta)|_K=0$ it is given by
\[ b(v,w)=\rip{D^2f(\theta)(v,w)}{f(\theta)}\qquad\text{for }v,w\in K, \]
which is symmetric because $D^2f(\theta)$ is symmetric. Let $p$ and $V\subset K$ be as in Lemma \ref{lem:subspace}. So $V$ is a real subspace of $\R^{2n}$ with $\dim_\R V=2r-p\ge r$, and $Q=q\le0$ on $V$. By Lemma \ref{lem:compare},
\[ \iota=\dim E^-\ge\dim_\R V=2r-p\ge r. \]

\emph{Upper bound.} Let $v\in E^-\cap iE^-$ and suppose that $v\ne0$. Write $v=iu$ with $u\in E^-$. Then $iv=-u\in E^-$ and $iv\neq0$, so $Q(v)<0$ and $Q(iv)<0$, which contradicts \eqref{eq:sum}. Hence $E^-\cap iE^-=0$. Both $E^-$ and $iE^-$ are real subspaces of $\R^{2n}$ of dimension $\iota$, so $2\iota\le2n$.

Since $1\le r\le\iota\le n$, there is at least one negative eigenvalue, and there are $2n-\iota\ge n$ positive ones. \qed

\begin{remark}\label{rem:invariance}
Two different symmetric maps occur in the proof: the map $L$ of $\R^{2n}$, which represents $Q$, and the map $M$ of $K$ in Lemma \ref{lem:subspace}, which represents $Q|_K$. For $v,w\in K$ we have $\rip{Mv}{w}=\rip{Lv}{w}$, so $M=\Pi_K\circ L|_K$, where $\Pi_K$ is the orthogonal projection of $\R^{2n}$ onto $K$. In general $L$ maps neither $K$ nor $V$ to itself, and the eigenvalues of $M$ are not eigenvalues of $L$. The proof does not compare these eigenvalues. It only uses that the two quadratic forms take the same values on $V\subset K$, together with Lemma \ref{lem:compare}.

For example, let $f(z_1,z_2)=(1+z_1z_2,z_2)$ and $\theta=0$. Then $f(\theta)=(1,0)$, $K=\C\times\{0\}$, and
\[ Q(v)=\abs{v_2}^2+2\re(v_1v_2),\qquad L(v_1,v_2)=(\overline{v_2},\,\overline{v_1}+v_2). \]
The eigenvalues of $L$ are $\frac12(1\pm\sqrt5)$, each with multiplicity $2$, so $Q$ is nondegenerate and $\iota=2$. On the other hand $Q|_K=0$, so $M=0$. Hence $r=1$, $p=0$ and $V=K$, and $L(1,0)=(0,1)\notin V$. In particular $Q|_K$ may be degenerate although $Q$ is nondegenerate, which is why $K^0$ has to be included in $V$.
\end{remark}

\begin{remark}
For $n=1$ we have $r=\iota=1$: at a critical point $\theta$ with $f(\theta)\ne0$, formula \eqref{eq:hess} reads $Q(v)=\re\bigl(f''(\theta)v^2\overline{f(\theta)}\bigr)$, with eigenvalues $\pm\abs{f''(\theta)f(\theta)}$. In Example \ref{ex:fail}(ii), $Df(0)$ is injective although $Df(0)^*f(0)=0$. This cannot happen for $m\le n$, and it is the only point where the proof uses that $m\le n$.
\end{remark}

\subsection{Proof of Theorem \ref{thm:B}}\label{ss:minima}
\begin{proof}
Choose an orthonormal basis $u_1,\dots,u_m$ of $\C^m$ with $u_1=w/\norm w$, and write $f(z)=\sum_{j=1}^mh_j(z)u_j$, where $h_j(z)=u_j^*f(z)$ is holomorphic on $\Omega$. Then $\norm{f(z)}^2=\sum_j\abs{h_j(z)}^2$. Since $f(\theta)=w=\norm w\,u_1$, we have $h_1(\theta)=\norm w$ and $h_j(\theta)=0$ for $j\ge2$. Let
\[ Z=\{z\in\Omega:\ h_2(z)=\dots=h_m(z)=0\}=\{z\in\Omega:\ f(z)\in\C w\}. \]
Then $\theta\in Z$, and $Z$ is an analytic subset of $\Omega$ defined by $m-1\le n-1$ holomorphic equations. Hence every irreducible component of the germ of $Z$ at $\theta$ has dimension at least $n-m+1\ge1$, and $Z$ contains the image of a nonconstant holomorphic map $\gamma:\{\abs t<\varepsilon\}\to\Omega$ with $\gamma(0)=\theta$; see e.g.\ \cite{Ch}. (We note that here we need to use the holomorphic version, instead of the standard version of the curve selection lemma for semi-algebraic sets in \cite{BCR}. This holomorphic version is needed for the maximum principle in the next paragraph.)

Let $U\subset\Omega$ be an open neighbourhood of $\theta$ with $\norm{f(z)}\ge\norm w$ for $z\in U$. After shrinking $\varepsilon$ we may assume that $\gamma$ takes values in $U$. On $Z$ we have $\norm{f(z)}=\abs{h_1(z)}$. So the holomorphic function $\varphi=h_1\circ\gamma$ satisfies $\abs{\varphi(t)}\ge\norm w=\abs{\varphi(0)}>0$ for $\abs t<\varepsilon$. By the minimum modulus principle, that is, the maximum principle applied to $1/\varphi$, the function $\varphi$ is constant, equal to $\norm w$. Hence $f(\gamma(t))=\norm w\,u_1=w$ for all $t$.

Since $\gamma$ is nonconstant and holomorphic, $\gamma(t)\ne\theta$ for $0<\abs t$ small, and the fibre $f^{-1}(w)$ contains the curve $\gamma(\{\abs t<\varepsilon\})$. This gives (i). Each point $\gamma(t)$ lies in $U$ and satisfies $\norm{f(\gamma(t))}^2=\norm w^2\le\norm{f(z)}^2$ for all $z\in U$. So $\gamma(t)$ is a local minimum of $\norm f^2$ with the same value as $\theta$; in particular $\theta$ is not an isolated local minimum.

For (ii), note that $\theta$ is a critical point of $F$ with $f(\theta)\ne0$, so $r\ge n-m+1$ by Theorem \ref{thm:A}. Since $\theta$ is a local minimum, the symmetric bilinear form $B=\nabla^2F(\theta)$ is positive semidefinite. Let $v\in\ker Df(\theta)$. Then $iv\in\ker Df(\theta)$, and by \eqref{eq:flip} we have $Q_\theta(iv)=-Q_\theta(v)$. Both numbers are $\ge0$, so $Q_\theta(v)=B(v,v)=0$. By the Cauchy--Schwarz inequality for positive semidefinite forms, $\abs{B(v,u)}^2\le B(v,v)B(u,u)=0$ for all $u$, so $v\in\ker B$. Since $\ker Df(\theta)$ is a complex subspace of complex dimension $r$, its real dimension is $2r$.
\end{proof}

For instance, in Example \ref{ex:fail}(i) the curve is the line $\{z_1=0\}$, on which $f\equiv(1,0)$. Example \ref{ex:fail}(ii) shows that Theorem \ref{thm:B} fails if there are more equations than unknowns.

\begin{remark}\label{rem:fibredimB}
If $m<n$, part (i) of Theorem \ref{thm:B} is automatic, since every fibre of $f$ has dimension at least $n-m\ge1$ at each of its points \cite{Ch}. The proof gives more. The function $1/h_1$ is holomorphic near $\theta$, and on $Z$ its modulus $1/\norm{f}$ attains a local maximum at $\theta$. By the maximum principle on each irreducible component of the germ of $Z$ at $\theta$ \cite{Ch}, $h_1$ is constant on $Z$ near $\theta$. So $f\equiv w$ on $Z$ near $\theta$, and the fibre $f^{-1}(w)$ has dimension at least $n-m+1$ at $\theta$, one more than a general fibre. For $m=1$ this says that $f$ is constant near $\theta$, which is the minimum modulus principle in $n$ variables.
\end{remark}

\begin{remark}\label{rem:fibredim}
In view of (ii) one may ask whether the curve $\gamma$ can be replaced by a complex analytic set through $\theta$, of dimension (or Zariski tangent dimension) at least $r$, on which $f$, or at least $F$, is constant. This is false. Let $n\ge2$ and
\[ f(z)=(1,z_1^2,\dots,z_{n-1}^2). \]
Then $F=\frac12\bigl(1+\sum_{j<n}\abs{z_j}^4\bigr)$ has a local minimum at $\theta=0$, with $f(\theta)=(1,0,\dots,0)\ne0$, $Df(\theta)=0$ and $\nabla^2F(\theta)=0$, so $r=n$. But the level set $\{F=F(\theta)\}$ is the line $L=\{z_1=\dots=z_{n-1}=0\}$. So every complex analytic set through $\theta$ on which $F$ is constant is contained in $L$, and has dimension and Zariski tangent dimension at most $1$. 

On the other hand, if the fibre $f^{-1}(w)$ is regarded as the complex space defined by the ideal generated by the components of $f-w$, then its Zariski tangent space at $\theta$ is always $\ker Df(\theta)$, of dimension exactly $r$.  The same happens for the level set $W=\{z\in\Omega:\ F(z)=F(\theta)\}$ with the non-reduced structure given by the ideal generated by $F-F(\theta)$ in the ring of germs of real-analytic functions at $\theta$. 
\end{remark}

\begin{corollary}\label{cor:minima}
Let $\Omega\subset\C^n$ be open and let $f:\Omega\to\C^n$ be holomorphic with discrete fibres. Then every local minimum of $\norm f^2$ is a root of $f$. This holds in particular in the following two cases:
\begin{enumerate}[label=(\arabic*)]
\item $Df(z)$ is invertible for every $z\in\Omega$;
\item $\Omega=\C^n$ and $f$ is proper, for example $f\in\PP\setminus\EE_1$, with $\EE_1$ as in the proof of Proposition \ref{prop:generic}.
\end{enumerate}
\end{corollary}
\begin{proof}
The first statement follows from Theorem \ref{thm:B}(i). In case (1) the fibres are discrete by the inverse function theorem. In case (2) every fibre is a compact analytic subset of $\C^n$. On each irreducible component of the fibre, every coordinate function attains its maximum modulus, so it is constant there by the maximum principle. Hence the fibre is finite. If $f\in\PP\setminus\EE_1$, then $\norm{f(z)}\to\infty$ as $\norm z\to\infty$ by the proof of Proposition \ref{prop:generic}, so $f$ is proper.
\end{proof}

\begin{remark}
Theorem \ref{thm:A} and Theorem \ref{thm:B} are purely local, and together they are stronger than \cite[Lemma 2]{SS}. Theorem \ref{thm:A} shows that a nondegenerate critical point $\theta$ with $f(\theta)\ne0$ is a saddle point, with the index estimate $r\le\iota\le n$. Theorem \ref{thm:B} shows that a local minimum $\theta$ with $f(\theta)\ne0$ is degenerate in a precise way: the fibre $f^{-1}(f(\theta))$ has positive dimension at $\theta$, and $\ker Df(\theta)\subset\ker\nabla^2F(\theta)$. A global hypothesis enters only to rule out such fibres. Thus Corollary \ref{cor:minima}(2) gives a proof of \cite[Lemma 2]{SS} under the hypothesis (a) of \cite{SS} alone, without the Morse condition (c), using the maximum principle as indicated in \cite{SS}, applied along the curve $\gamma$. Under (c), a critical point which is not a local minimum has a negative eigenvalue, which is what is needed in \cite[Lemma 3]{SS}; Theorem \ref{thm:A} gives this directly, without (a).
\end{remark}

\subsection{All values of the index occur in Theorem \ref{thm:A}}\label{ss:sharp}
Theorem \ref{thm:A} gives $n-m+1\le r\le\iota\le n$ at a nondegenerate critical point $\theta$ of $\norm f^2$ with $f(\theta)\ne0$. We show that each of these inequalities is sharp, in the strongest sense: every pair $(r,\iota)$ allowed by them occurs, and the values $r=n-m+1$ and $\iota\in[n-m+1,n]$ occur on nonempty open sets of polynomial maps. (Theorem \ref{thm:B} concerns local minima, whose index is $0$. Its inclusion $\ker Df(\theta)\subset\ker\nabla^2F(\theta)$ can hold with $r=n$ and $\nabla^2F(\theta)=0$; see Remark \ref{rem:fibredim}.)

\begin{proposition}\label{prop:sharp}
Let $1\le m\le n$.
\begin{enumerate}[label=(\roman*)]
\item Let $r,\iota$ be integers with $n-m+1\le r\le\iota\le n$, and let $f:\C^n\to\C^m$ be the polynomial map
\[ f(z)=\Bigl(1+\sum_{j=1}^{\iota}z_j^2,\ z_{r+1},\ \dots,\ z_n,\ 0,\ \dots,\ 0\Bigr), \]
with $n-r\le m-1$ linear components $z_{r+1},\dots,z_n$, followed by $m-1-(n-r)$ zeros. Then $\theta=0$ is a nondegenerate critical point of $\norm f^2$ with $f(\theta)\ne0$, $\dim_\C\ker Df(\theta)=r$, and index $\iota$.
\item Let $\mathbf d=(d_1,\dots,d_m)$ with $d_1\ge2$, and let $n-m+1\le\iota\le n$. Then there is a nonempty open set $U_\iota\subset\PP^m$ such that for every $f\in U_\iota$ the function $\norm f^2$ has a nondegenerate critical point $\theta$ with $f(\theta)\ne0$, $\dim_\C\ker Df(\theta)=n-m+1$, and index $\iota$.
\end{enumerate}
\end{proposition}

\begin{proof}
(i) Write $f=(f_1,\dots,f_m)$, so that $f_1(z)=1+\sum_{j\le\iota}z_j^2$, $f_{1+k}(z)=z_{r+k}$ for $1\le k\le n-r$, and $f_i=0$ for $i>n-r+1$. In particular $f(0)=e_1\ne0$.

\emph{First derivatives.} For $z,v\in\C^n$ we have $Df(z)v=\bigl(Df_1(z)v,\dots,Df_m(z)v\bigr)$, where $Df_i(z)v=\sum_{j=1}^n\partial_jf_i(z)\,v_j$. Since $\partial_jf_1(z)=2z_j$ for $j\le\iota$ and $\partial_jf_1=0$ for $j>\iota$, and since the other components are linear or zero,
\[ Df(z)v=\Bigl(2\sum_{j\le\iota}z_jv_j,\ v_{r+1},\ \dots,\ v_n,\ 0,\ \dots,\ 0\Bigr). \]
At $z=\theta=0$ the first component vanishes, so
\[ Df(0)v=\bigl(0,\ v_{r+1},\ \dots,\ v_n,\ 0,\ \dots,\ 0\bigr)\in\C^m. \]
Hence $\operatorname{rank}Df(0)=n-r$ and $\ker Df(0)=\{v:\ v_{r+1}=\dots=v_n=0\}=\C^r\times\{0\}$, so $\dim_\C\ker Df(0)=r$. Moreover, for $v,w\in\C^n$,
\[ \rip{Df(0)v}{Df(0)w}=\re\sum_{j>r}v_j\overline{w_j}. \]
The adjoint is $Df(0)^*u=(0,\dots,0,u_2,\dots,u_{n-r+1})$ for $u\in\C^m$, with $r$ leading zeros. As $f(0)=e_1$ has $u_2=\dots=u_m=0$, we get $\nabla F(0)=Df(0)^*f(0)=0$ by \eqref{eq:grad}. So $\theta=0$ is a critical point of $F=\frac12\norm f^2$.

\emph{Second derivatives.} We have $D^2f(z)(v,w)=\bigl(D^2f_1(z)(v,w),\dots,D^2f_m(z)(v,w)\bigr)$, where $D^2f_i(z)(v,w)=\sum_{j,l=1}^n\partial_j\partial_lf_i(z)\,v_jw_l$. Here $\partial_j\partial_lf_1=2$ if $j=l\le\iota$ and $\partial_j\partial_lf_1=0$ otherwise, while all second derivatives of $f_2,\dots,f_m$ vanish. So for every $z$, in particular for $z=0$,
\[ D^2f(z)(v,w)=\Bigl(2\sum_{j\le\iota}v_jw_j,\ 0,\ \dots,\ 0\Bigr), \qquad \rip{D^2f(0)(v,w)}{f(0)}=\re\Bigl(2\sum_{j\le\iota}v_jw_j\cdot\overline1\Bigr)=2\re\sum_{j\le\iota}v_jw_j. \]

\emph{The Hessian.} By \eqref{eq:hess} and the two formulas above,
\[ \nabla^2F(0)(v,w)=\re\sum_{j>r}v_j\overline{w_j}+2\re\sum_{j\le\iota}v_jw_j. \]
Put $w=v$ and write $v_j=x_j+iy_j$. Then $\re(v_j\overline{v_j})=\abs{v_j}^2=x_j^2+y_j^2$ and $\re(v_j^2)=x_j^2-y_j^2$. Since $r\le\iota$, the index set $\{1,\dots,n\}$ splits into $j\le r$ (only the second sum contributes), $r<j\le\iota$ (both sums contribute) and $j>\iota$ (only the first sum contributes). Hence
\[ Q(v)=\nabla^2F(0)(v,v)=\sum_{j\le r}(2x_j^2-2y_j^2)+\sum_{r<j\le\iota}(3x_j^2-y_j^2)+\sum_{j>\iota}(x_j^2+y_j^2). \]
This quadratic form on $\R^{2n}$ is diagonal and has no zero coefficient. Its negative coefficients are those of $y_1,\dots,y_\iota$. So $Q$ is nondegenerate with exactly $\iota$ negative eigenvalues, and so is the Hessian $2\nabla^2F(0)$ of $\norm f^2$.

(ii) Let $f^0$ be the map in (i) with $r=n-m+1$. Its first component has degree $2\le d_1$, and the others have degree at most $1$, so $f^0\in\PP^m$. Consider $\Phi(f,z)=\nabla F_f(z)=Df(z)^*f(z)$ on $\PP^m\times\C^n$, as in the proof of Proposition \ref{prop:genericnonroot}. It is a real polynomial map, $\Phi(f^0,0)=0$, and $\partial_z\Phi(f^0,0)=\nabla^2F_{f^0}(0)$ by \eqref{eq:dPhi}, which is invertible by (i). By the implicit function theorem, there are an open neighbourhood $U$ of $f^0$ and a continuous map $f\mapsto\theta(f)$ on $U$ with $\theta(f^0)=0$ and $\nabla F_f(\theta(f))=0$. The quantities $f(\theta(f))$, $Df(\theta(f))$ and $\nabla^2F_f(\theta(f))$ depend continuously on $f$. So after shrinking $U$, for all $f\in U$: $f(\theta(f))\ne0$; $\nabla^2F_f(\theta(f))$ is invertible and has $\iota$ negative eigenvalues, since no eigenvalue crosses $0$; and $\operatorname{rank}Df(\theta(f))\ge\operatorname{rank}Df^0(0)=m-1$, since a nonzero $(m-1)\times(m-1)$ minor stays nonzero. On the other hand $\operatorname{rank}Df(\theta(f))\le m-1$ by the proof of Theorem \ref{thm:A}, because $\theta(f)$ is a critical point with $f(\theta(f))\ne0$. Hence $\dim_\C\ker Df(\theta(f))=n-m+1$. Put $U_\iota=U$.
\end{proof}

\begin{remark}
(1) A nonempty open set has positive measure. So, by Proposition \ref{prop:sharp}(ii), no value $\iota\in[n-m+1,n]$ can be excluded for generic maps: for each such $\iota$, the maps having a non-root critical point of index $\iota$ form a set of positive measure, and most of them lie outside the exceptional set of Proposition \ref{prop:genericnonroot}. For $m=n$ this says that $r=1$, and every index between $1$ and $n$ occurs. For $m=1$ it says that $r=\iota=n$, in accordance with Theorem \ref{thm:A}.

(2) The assumption $d_1\ge2$ in (ii) cannot be dropped. If all $d_i=1$, then $f(z)=c+Bz$ and $Df\equiv B$. For $B$ of rank $m$, which holds outside a set of measure zero, $\nabla F(z)=B^*f(z)=0$ forces $f(z)=0$, so $\norm f^2$ has no critical point $\theta$ with $f(\theta)\ne0$.

(3) The example of Remark \ref{rem:nonsquare} is the case $r=\iota=n-m+1$ of (i), after a permutation of the variables.
\end{remark}

\subsection{Known facts on BNQN}\label{ss:bnqn}
A \emph{saddle point} is a nondegenerate critical point whose Hessian has at least one negative eigenvalue. Let $F:\R^q\to\R$ be a polynomial which has compact sublevel sets and is a Morse function. By \cite[Theorem 1.1]{T} (see also \cite{TTNNNH}), the BNQN sequence $(x_k)$ converges to a critical point of $F$ for every $x_0\in\R^q$, since the descent property excludes divergence to infinity. Moreover, for $(\delta_0,\dots,\delta_q)$ outside a set of measure zero in $\R^{q+1}$, the limit is not a saddle point if $x_0$ is outside a set of measure zero. In \cite{T} these facts are stated for $0<\tau<1$ and with an initial step size smaller than $1$ in the line search. For functions $F$ as above, the same arguments apply to every $\tau>0$ and to the initial step size $1$ used here. Two of these facts do not need compact sublevel sets or the Morse condition, provided $w$ is normalised as mentioned after Definition \ref{def:bnqn}: every cluster point of $(x_k)$ is a critical point of $F$, and, for $(\delta_0,\dots,\delta_q)$ outside a set of measure zero, the set of initial points $x_0$ for which $(x_k)$ converges to a saddle point has measure zero \cite[Theorem 1.1]{T}.

Concerning the rate of convergence, let $x^*$ be a non-degenerate local minimum of $F$, and put $e=x-x^*$. Since $\nabla^2F(x^*)$ is positive definite, for $x$ near $x^*$ the algorithm chooses $j=0$ and $\gamma=1$. As $\nabla F(x)=\nabla^2F(x)e+O(\norm e^2)$, we get
\begin{equation}\label{eq:rate}
T(x)-x^*=\bigl(\nabla^2F(x)+\delta_0\norm{\nabla F(x)}^\tau\id\bigr)^{-1}\bigl(\delta_0\norm{\nabla F(x)}^\tau e+O(\norm e^2)\bigr)=O\bigl(\norm e^{1+\min(1,\tau)}\bigr).
\end{equation}
So the convergence is quadratic if $\tau\ge1$.

\subsection{Proof of Theorem \ref{thm:C}}
Let $\EE$ be as in Proposition \ref{prop:generic}, and let $f\in\PP\setminus\EE$. Then $F=\frac12\norm f^2$ is a polynomial on $\R^{2n}$ with compact sublevel sets, and it is a Morse function. So the facts in Section \ref{ss:bnqn} apply with $q=2n$.

Let $\theta$ be a critical point of $F$. If $f(\theta)\ne0$, then $\theta$ is a saddle point by Theorem \ref{thm:A}. If $f(\theta)=0$, then $\theta$ is a nondegenerate minimum by Corollary \ref{cor:roots}. Since $(z_k)$ converges to a critical point of $F$ for every $z_0$, this proves (i). For $(\delta_0,\dots,\delta_{2n})$ outside a set $\Delta$ of measure zero, the set $N$ of initial points $z_0$ for which the limit is a saddle point has measure zero. For $z_0\notin N$ the limit is a root of $f$, which is (ii). Finally, (iii) follows from \eqref{eq:rate}. \qed

\begin{remark}[Maps without roots]\label{rem:noroots}
The genericity assumption in Theorem \ref{thm:C} cannot be dropped, while Theorem \ref{thm:A} needs no such assumption. Let $\EE_1$ be the set from the proof of Proposition \ref{prop:generic}. If $f\notin\EE_1$, then the homogenized system has no zeros at infinity, so by B\'ezout's theorem $f$ has $d_1\cdots d_n\ge1$ roots, counted with multiplicity. Hence every $f\in\PP$ without roots lies in $\EE_1\subset\EE$. For such $f$, Theorem \ref{thm:A} says that every nondegenerate critical point of $F$ is a saddle point. In particular, $F$ has no nondegenerate local minimum. By \cite[Theorem 1.1]{T}, every cluster point of the BNQN sequence is a critical point of $F$, and if $F$ has at most countably many critical points, then either $(z_k)$ converges or $\norm{z_k}\to\infty$. (As in Section \ref{ss:bnqn}, the arguments there apply to every $\tau>0$ and to the initial step size $1$.)

For example, let $n=2$ and $f(x,y)=(x,1+xy)$. Then $f$ has no root, and $F(x,y)\to0$ along $x\to0$, $y=-1/x$. By \eqref{eq:grad}, $\nabla F=Df^*f=\bigl(x+\bar y(1+xy),\,\bar x(1+xy)\bigr)$, which vanishes only at $\theta=(0,0)$. There $f(\theta)=(0,1)$ and $Df(\theta)=\operatorname{diag}(1,0)$, so $r=1$. With $x=a+ib$ and $y=c+id$, the quadratic part of $2F$ at $\theta$ is $(a^2+2ac)+(b^2-2bd)$. Both $2\times2$ blocks have determinant $-1$, so $\theta$ is a nondegenerate critical point of index $\iota=2$, in accordance with Theorem \ref{thm:A}. The top-degree parts $(x,xy)$ have the common zero $(0,1)$, so $f\in\EE_1$. For $(\delta_0,\dots,\delta_4)$ outside a set of measure zero and $z_0$ outside a set of measure zero, the BNQN sequence does not converge to the saddle point $\theta$, so $\norm{z_k}\to\infty$ and $F(z_k)$ decreases along the valley $xy\approx-1$.

Similarly, if $f$ is a Keller map, that is, $\det Df$ is a nonzero constant, then a critical point $\theta$ of $F$ satisfies $Df(\theta)^*f(\theta)=0$ by \eqref{eq:grad}, hence $f(\theta)=0$. So if $f$ has no root, then $F$ has no critical point at all, and $\norm{z_k}\to\infty$ for every $z_0$. This would be the behaviour of BNQN on a counterexample to the Jacobian conjecture which omits some value $c$ (see \cite{Alp}), applied to $f-c$. Such a counterexample is necessarily in $\EE_1$: otherwise $f$ would be proper, hence a finite covering of the simply connected space $\C^n$, and therefore bijective.
\end{remark}

\subsection{Proof of Theorem \ref{thm:D}}\label{ss:proofD}
We first show that BNQN cannot accumulate at a nondegenerate critical point without converging to it. This strengthens the local stable-center manifold result for BNQN in \cite{T} (see also \cite{TTNNNH} for New Q-method), and extends the result in \cite{T} that non-degenerate local minima are attractors of BNQN.

\begin{lemma}\label{lem:isolated}
Let $F:\R^q\to\R$ be a $C^2$ function, let $(x_k)$ be a BNQN sequence for $F$ (recall that in the case $F$ does not have compact sublevels we need to normalise $w$), and let $\theta$ be a nondegenerate critical point of $F$ which is a cluster point of $(x_k)$. Then $x_k\to\theta$.
\end{lemma}
\begin{proof}
Let $\delta^*=\max_j\abs{\delta_j}$. Since $\nabla^2F(\theta)$ is invertible and $\nabla F(\theta)=0$, there are $\varepsilon>0$, $\mu>0$ and $K>0$ such that for all $x$ in the closed ball $\bar B(\theta,\varepsilon)$: every eigenvalue $\lambda$ of $\nabla^2F(x)$ satisfies $\abs\lambda\ge2\mu$, $\delta^*\norm{\nabla F(x)}^\tau\le\mu$, $\norm{\nabla F(x)}\le K\norm{x-\theta}$, and $\theta$ is the only critical point of $F$ in $\bar B(\theta,\varepsilon)$. For such $x$ with $\nabla F(x)\ne0$, every eigenvalue of the matrix $A$ in Definition \ref{def:bnqn} has absolute value at least $\mu$. So $\norm{\abs A^{-1}}\le1/\mu$, and since $\gamma\le1$ (indeed, near $\theta$ we have $\gamma =1$ by \cite{T}) and the normalisation can only shorten $w$,
\[ \norm{T(x)-x}\le\norm w\le\frac{\norm{\nabla F(x)}}{\mu}\le\frac K\mu\norm{x-\theta}. \]
Suppose that $x_k\not\to\theta$. Then there is $\rho\in(0,\varepsilon]$ such that $x_k\notin B(\theta,\rho)$ for infinitely many $k$. Choose $s>0$ with $s(1+K/\mu)<\rho$. As $\theta$ is a cluster point, $x_k\in B(\theta,s)$ for infinitely many $k$. If $x_{k_0}\in B(\theta,s)$ and $k>k_0$ is the first index with $x_k\notin B(\theta,\rho)$, then $x_{k-1}$ belongs to $B(\theta,\rho)$ but  $x_{k-1}\notin B(\theta,s)$, because otherwise $\norm{x_k-\theta}\le(1+K/\mu)\norm{x_{k-1}-\theta}<\rho$. So infinitely many terms of $\{x_k\}$ lie in the compact annulus $\{s\le\norm{x-\theta}\le\rho\}$. They have a cluster point there, which is a critical point of $F$ by Section \ref{ss:bnqn}. This contradicts the choice of $\varepsilon$.
\end{proof}

\begin{proof}[Proof of Theorem \ref{thm:D}]
Let $\EE'$ be as in Proposition \ref{prop:genericnonroot}, and let $f\in\PP^m\setminus\EE'$. Then every critical point $\theta$ of $F$ with $f(\theta)\ne0$ is nondegenerate.

\emph{Local minima.} Let $\theta$ be a local minimum of $F$ with $f(\theta)\ne0$. By Theorem \ref{thm:B}(ii), $\ker\nabla^2F(\theta)$ contains $\ker Df(\theta)$, which has complex dimension $r\ge n-m+1\ge2$. So $\theta$ is a degenerate critical point, which is impossible. Hence every local minimum of $F$ is a root of $f$.

\emph{Cluster points.} By Theorem \ref{thm:A}, every critical point $\theta$ of $F$ with $f(\theta)\ne0$ is a saddle point, with index $\iota\ge r\ge n-m+1$. By Section \ref{ss:bnqn}, every cluster point of $(z_k)$ is a critical point of $F$. If a cluster point $\theta$ is not a root of $f$, then it is a nondegenerate critical point, so $z_k\to\theta$ by Lemma \ref{lem:isolated}. This proves (i). By Section \ref{ss:bnqn}, for $(\delta_0,\dots,\delta_{2n})$ outside a set $\Delta$ of measure zero, the set $N$ of initial points $z_0$ for which $(z_k)$ converges to a saddle point has measure zero. For $z_0\notin N$, by (i), no cluster point of $(z_k)$ is a saddle point, so every cluster point is a root of $f$. This proves (ii).
\end{proof}

\subsection{Genericity for holomorphic maps, and extensions of Theorems \ref{thm:A}  and \ref{thm:D} to the analytic setting}\label{ss:entire}
In this subsection we extend Propositions \ref{prop:generic} and \ref{prop:genericnonroot} from polynomial maps to all holomorphic maps. When this is done, Theorem \ref{thm:D} is straightforwardly extended to the case of systems of analytic equations.  Theorem \ref{thm:A} is also readily extended to the case of analytic equations, provided we caution that in this case the sequence $\{x_k\}$ may converge to infinity, since the function $F$ then is rarely a proper map.

Let $m\le n$, and let $\mathcal O=\mathcal O(\C^n,\C^m)$ be the space of holomorphic maps $f:\C^n\to\C^m$, with the topology of uniform convergence on compact sets. For $f\in\mathcal O$ we write $F_f=\frac12\norm f^2$. We call a root $z$ of $f$ \emph{regular} if $Df(z)$ has rank $m$, that is, if the $m\times n$ matrix $Df(z)$ is onto $\C^m$. For a bounded open set $K\subset\C^n$ let $\mathcal A_K$ be the set of all $f\in\mathcal O$ such that every critical point $z$ of $F_f$ in $\overline K$ is either a regular root of $f$ or a nondegenerate critical point with $f(z)\ne0$. 

We first prove the genericity result for the space $\mathcal O$, and then after that explains how this genericity can be extended to vector subspaces of $\mathcal O$ satisfying certain conditions. 

\begin{proposition}\label{prop:entire}
Let $m\le n$.
\begin{enumerate}[label=(\roman*)]
\item For every bounded open set $K\subset\C^n$, the set $\mathcal A_K$ is open and dense in $\mathcal O$.
\item Let $K_1\subset K_2\subset\cdots$ be bounded open sets with $\bigcup_jK_j=\C^n$, for example the open balls of radius $j$. Then $\mathcal G:=\bigcap_{j\ge1}\mathcal A_{K_j}$ is the set of all $f\in\mathcal O$ such that every root of $f$ is regular and every critical point $\theta$ of $F_f$ with $f(\theta)\ne0$ is nondegenerate. In particular $\mathcal G$ does not depend on the choice of the sets $K_j$, and it is a dense $G_\delta$ subset of $\mathcal O$.
\item Let $f\in\mathcal G$. Then the zero set of $f$ is empty or a closed complex submanifold of $\C^n$ of dimension $n-m$. The critical points $\theta$ of $F_f$ with $f(\theta)\ne0$ form a closed discrete subset of $\C^n$, so every compact set contains only finitely many of them. Each of them is a saddle point whose index satisfies $n-m+1\le\dim_\C\ker Df(\theta)\le\iota\le n$. Every local minimum of $F_f$ is a root of $f$.
\item For $m=n$, a root is regular if and only if it is a nondegenerate critical point of $F_f$, so $\mathcal G$ is the set of all $f\in\mathcal O$ for which $F_f$ is a Morse function on $\C^n$.
\end{enumerate}
\end{proposition}

In contrast to $\mathcal A_K$, the set $\mathcal G$ is not open in general, because degenerate critical points can come in from infinity. For example, let $m=n=1$, $f(z)=z$, and for $p\in\C\setminus\{0\}$ let
\[ h_p(z)=z-\frac{z^2}{p}+\frac{z^3}{3p^2},\qquad h_p'(z)=\Bigl(1-\frac zp\Bigr)^2. \]
Then $f\in\mathcal G$, and $h_p\to f$ in $\mathcal O$ as $\abs p\to\infty$. But $h_p'(p)=h_p''(p)=0$ and $h_p(p)=p/3\ne0$, so by \eqref{eq:hess} the Hessian of $F_{h_p}$ at the critical point $p$ is zero. Hence $h_p\notin\mathcal G$.

The proof of density uses the parametric transversality theorem, a consequence of Sard's theorem; see \cite[Chapter 2, Section 3]{GP} or \cite[Chapter 3, Theorem 2.7]{Hi}. We use it in the following form. Let $W\subset\R^p\times\R^q$ be open, and let $\Psi:W\to\R^k$ be a $C^\infty$ map such that $D\Psi(a,x)$ is onto at every $(a,x)\in W$ with $\Psi(a,x)=0$. Then for almost every $a\in\R^p$, the partial derivative $D_x\Psi(a,x)$ is onto at every $x$ with $(a,x)\in W$ and $\Psi(a,x)=0$. Its proof is the argument given in the proof of Proposition \ref{prop:genericnonroot} for the map $\Phi$ there.

\begin{proof}[Proof of Proposition \ref{prop:entire}]
\emph{Step 1: the space $\mathcal O$.} The topology of $\mathcal O$ is defined by the seminorms $p_R(f)=\sup_{\norm z\le R}\norm{f(z)}$, $R=1,2,\dots$, and the sets $\{h\in\mathcal O:\ p_R(h-f)<\varepsilon\}$ with $R\in\mathbb N$ and $\varepsilon>0$ form a basis of neighbourhoods of $f$. By Weierstrass' theorem, a locally uniform limit of holomorphic maps is holomorphic, so $\mathcal O$ is a Fréchet space. In particular it is metrisable and a Baire space.

\emph{Step 2: convergence of derivatives.} Let $f_k\to f$ in $\mathcal O$. By the Cauchy estimates, $Df_k\to Df$ and $D^2f_k\to D^2f$ uniformly on compact sets. The gradient and the Hessian of $F_f$ are given by \eqref{eq:grad} and \eqref{eq:hessmap} in terms of $f$, $Df$, $D^2f$ and their complex conjugates. Hence $\nabla F_{f_k}\to\nabla F_f$ and $\nabla^2F_{f_k}\to\nabla^2F_f$ uniformly on compact sets. Consequently, if moreover $z_k\to z$, then $f_k(z_k)\to f(z)$, $Df_k(z_k)\to Df(z)$, $\nabla F_{f_k}(z_k)\to\nabla F_f(z)$ and $\nabla^2F_{f_k}(z_k)\to\nabla^2F_f(z)$.

\emph{Step 3: no non-root critical points near a regular root.} Let $f_k\to f$ in $\mathcal O$, let $z$ be a regular root of $f$, and let $z_k\to z$ be critical points of $F_{f_k}$. Then $f_k(z_k)=0$ for all large $k$. Indeed, the $m\times m$ matrix $Df(z)Df(z)^*$ is invertible, since $Df(z)$ has rank $m$, so by Step 2 the matrix $Df_k(z_k)Df_k(z_k)^*$ is invertible for large $k$. As $Df_k(z_k)^*f_k(z_k)=\nabla F_{f_k}(z_k)=0$ by \eqref{eq:grad}, we get $Df_k(z_k)Df_k(z_k)^*f_k(z_k)=0$, hence $f_k(z_k)=0$. (Taking $f_k=f$ for all $k$: near a regular root of $f$, every critical point of $F_f$ is a root.)

\emph{Step 4: $\mathcal A_K$ is open.} Since $\mathcal O$ is metrisable, it suffices to show that the complement of $\mathcal A_K$ is sequentially closed. Let $f_k\notin\mathcal A_K$ with $f_k\to f$, and let $z_k\in\overline K$ be critical points of $F_{f_k}$ which are either roots of $f_k$ with $\operatorname{rank}Df_k(z_k)<m$, or degenerate critical points with $f_k(z_k)\ne0$. As $\overline K$ is compact, we may assume that $z_k\to z\in\overline K$, and that one of the two cases occurs for all $k$. By Step 2, $z$ is a critical point of $F_f$. In the first case $f(z)=\lim f_k(z_k)=0$, and all $m\times m$ minors of $Df(z)$ vanish, being limits of the minors of $Df_k(z_k)$; so $z$ is a root of $f$ which is not regular. In the second case $\det\nabla^2F_f(z)=\lim\det\nabla^2F_{f_k}(z_k)=0$. If $f(z)\ne0$, then $z$ is a degenerate critical point with $f(z)\ne0$. If $f(z)=0$, then $z$ is not a regular root, by Step 3. In all cases $f\notin\mathcal A_K$.

\emph{Step 5: $\mathcal G$ is dense.} Let $f\in\mathcal O$. For $(c,B)\in\C^m\times\C^{m\times n}$, which we identify with $\R^{2m+2mn}$, put $f_{c,B}(z)=f(z)+c+Bz$. We show that $f_{c,B}\in\mathcal G$ for almost every $(c,B)$.

First, let $\Psi_1(c,B,z)=f_{c,B}(z)\in\C^m$, on $\C^m\times\C^{m\times n}\times\C^n$. Its derivative with respect to $c$ is the identity of $\C^m$, so $D\Psi_1$ is onto everywhere, and $D_z\Psi_1(c,B,z)=Df_{c,B}(z)$. By the parametric transversality theorem, for almost every $(c,B)$ the matrix $Df_{c,B}(z)$ has rank $m$ at every root $z$ of $f_{c,B}$, that is, every root is regular.

Next, let $W=\{(c,B,z):\ f_{c,B}(z)\neq0\}$, which is open, and $\Psi_2(c,B,z)=\nabla F_{f_{c,B}}(z)=Df_{c,B}(z)^*f_{c,B}(z)\in\C^n$ on $W$, by \eqref{eq:grad}. Let $(c,B,z)\in W$ and $b\in\C^n$. Put $w=f_{c,B}(z)\ne0$, $\beta=\norm w^{-2}wb^*\in\C^{m\times n}$ and $\gamma=-\beta z\in\C^m$. For real $t$ we have $f_{c+t\gamma,B+t\beta}(z)=w+t(\gamma+\beta z)=w$ and $Df_{c+t\gamma,B+t\beta}(z)=Df_{c,B}(z)+t\beta$. Hence
\[ \frac{d}{dt}\Big|_{t=0}\Psi_2(c+t\gamma,B+t\beta,z)=\beta^*w=\norm w^{-2}\,b\,(w^*w)=b. \]
So $D\Psi_2$ is onto at every point of $W$. Moreover $D_z\Psi_2(c,B,z)=\nabla^2F_{f_{c,B}}(z)$, as in the proof of Proposition \ref{prop:genericnonroot}. By the parametric transversality theorem, for almost every $(c,B)$, every critical point $z$ of $F_{f_{c,B}}$ with $f_{c,B}(z)\ne0$ is nondegenerate.

Thus there is a set $N_f$ of measure zero such that $f_{c,B}\in\mathcal G$ for $(c,B)\notin N_f$. Now let $U$ be a neighbourhood of $f$. By Step 1 it contains a set $\{h:\ p_R(h-f)<\varepsilon\}$. Since $p_R(f_{c,B}-f)\le\norm c+R\norm B$, it contains $f_{c,B}$ for all $(c,B)$ in the nonempty open set $\{\norm c+R\norm B<\varepsilon\}$. This set has positive measure, so it contains some $(c,B)\notin N_f$. Hence $U\cap\mathcal G\ne\emptyset$.

\emph{Step 6: conclusion.} Since $\mathcal G\subset\mathcal A_K$, Steps 4 and 5 prove (i). For (ii), every point of $\C^n$ lies in some $K_j$, so $f\in\bigcap_j\mathcal A_{K_j}$ if and only if every critical point of $F_f$ is a regular root or a nondegenerate critical point with $f\ne0$. Every root of $f$ is a critical point of $F_f$, so this is the description in (ii), which does not depend on the sets $K_j$. The set $\mathcal G$ is a countable intersection of open sets, and it is dense by Step 5.

For (iii), let $f\in\mathcal G$. Since $0$ is a regular value of $f$, the holomorphic implicit function theorem shows that the zero set is empty or a closed complex submanifold of dimension $n-m$. Let $C$ be the set of critical points $\theta$ of $F_f$ with $f(\theta)\ne0$. By the inverse function theorem applied to $\nabla F_f$, each point of $C$ has a neighbourhood containing no other critical point. Let $\theta_k\in C$ converge to $\theta$. Then $\theta$ is a critical point of $F_f$. If $f(\theta)=0$, then $\theta$ is a regular root, and Step 3 with $f_k=f$ gives $f(\theta_k)=0$ for large $k$, a contradiction. So $\theta\in C$. Hence $C$ is closed and discrete, and meets every compact set in a finite set. By Theorem \ref{thm:A}, each $\theta\in C$ is a saddle point with $n-m+1\le r\le\iota\le n$. Finally, let $\theta$ be a local minimum of $F_f$ with $f(\theta)\ne0$. By Theorem \ref{thm:B}(ii), $\ker\nabla^2F_f(\theta)$ contains $\ker Df(\theta)\neq0$, so $\theta$ is degenerate, which is impossible. So every local minimum of $F_f$ is a root.

For (iv), let $m=n$. A root $z$ is regular if and only if $Df(z)$ is invertible, which by Corollary \ref{cor:roots} holds if and only if $z$ is a nondegenerate critical point of $F_f$.
\end{proof}

\begin{remark}
(1) The set $\mathcal G$ is residual, that is, it contains a countable intersection of open dense sets. So the intersection of $\mathcal G$ with any other residual subset of $\mathcal O$ is again dense. Unlike in Propositions \ref{prop:generic} and \ref{prop:genericnonroot}, there is no natural measure on $\mathcal O$, and the exceptional set $\mathcal O\setminus\mathcal G$ is described only topologically.

(2) The proof of density only perturbs $f$ by affine maps $c+Bz$. So the same argument applies to any space of holomorphic maps which contains the affine maps and whose topology is at least as fine as that of $\mathcal O$, for example the space $\PP^m$ of polynomial maps of bounded degrees. In that case Step 5 gives more: the exceptional set has measure zero, as in Proposition \ref{prop:genericnonroot}.

(3) For $m=n$ the last statement of (iii) and the description of $\mathcal G$ as the set of Morse maps recover, for holomorphic maps, the parts of Proposition \ref{prop:generic} which do not concern compact sublevel sets. A holomorphic map need not be proper, so the critical set of $F_f$ may be infinite, and BNQN sequences may be unbounded. The proof of Theorem \ref{thm:D} uses only the conclusions of (iii) and the facts on BNQN in Section \ref{ss:bnqn}. So, provided these facts hold for the real-analytic function $F_f$, the conclusions (i) and (ii) of Theorem \ref{thm:D} hold for every $f\in\mathcal G$, for every $m\le n$.
\end{remark}

\begin{proposition}\label{prop:entireW}
Let $m\le n$, and let $W\subset\mathcal O$ be a complex vector subspace, equipped with a topology which makes it a topological vector space. Assume:
\begin{enumerate}[label=(\alph*)]
\item the inclusion $W\hookrightarrow\mathcal O$ is continuous, that is, the topology of $W$ is at least as fine as the topology of uniform convergence on compact sets;
\item for every compact set $K\subset\C^n$ there is a finite-dimensional subspace $V_K\subset W$ such that for every $z\in K$ the $1$-jet map
\[ V_K\to\C^m\times\C^{m\times n},\qquad u\mapsto\bigl(u(z),Du(z)\bigr), \]
is onto.
\end{enumerate}
Let $\mathcal{G}$ be the set constructed in the proof of Proposition \ref{prop:entire}.  Then:
\begin{enumerate}[label=(\roman*)]
\item for every bounded open set $K\subset\C^n$, the set $\mathcal A_K\cap W$ is open and dense in $W$;
\item if $W$ is a Baire space, for example a Fréchet or a Banach space, then $\mathcal G\cap W$ is a dense $G_\delta$ subset of $W$;
\item if $W$ contains all affine maps $z\mapsto c+Bz$, with $c\in\C^m$ and $B\in\C^{m\times n}$, then (b) holds with $V_K$ the space of affine maps for every $K$, $\mathcal G\cap W$ is dense in $W$ without the Baire assumption, and for every $f\in W$ the set of $(c,B)\in\C^m\times\C^{m\times n}$ with $f+c+Bz\notin\mathcal G$ has Lebesgue measure zero. In particular, if $W$ is finite-dimensional, then $W\setminus\mathcal G$ has Lebesgue measure zero in $W$.
\end{enumerate}
Every $f\in\mathcal G\cap W$ has the properties in Proposition \ref{prop:entire}(iii) and (iv).
\end{proposition}

\begin{proof}
(i) The set $\mathcal A_K$ is open in $\mathcal O$ by Step 4 of the proof of Proposition \ref{prop:entire}, so $\mathcal A_K\cap W$ is open in $W$ by (a). For density, let $f\in W$, let $u_1,\dots,u_p$ be a basis of $V_{\overline K}$ over $\R$, and put $f_a=f+\sum_ka_ku_k$ for $a\in\R^p$. Let $\Psi_1(a,z)=f_a(z)$ and $\Psi_2(a,z)=Df_a(z)^*f_a(z)$, the latter on the open set where $f_a(z)\ne0$, both for $z$ in a neighbourhood of $\overline K$ on which (b) still holds. Let $z$ be such a point. By (b) there is $u\in V_{\overline K}$ with $u(z)$ arbitrary, so $D_a\Psi_1(a,z)$ is onto $\C^m$. If $w=f_a(z)\ne0$ and $b\in\C^n$, then by (b) there is $u\in V_{\overline K}$ with $u(z)=0$ and $Du(z)=\norm w^{-2}wb^*$, and the derivative of $\Psi_2$ in the direction $u$ is $Du(z)^*w+Df_a(z)^*u(z)=b$. So $D_a\Psi_2(a,z)$ is onto $\C^n$. Moreover $D_z\Psi_1(a,z)=Df_a(z)$ and $D_z\Psi_2(a,z)=\nabla^2F_{f_a}(z)$. By the parametric transversality theorem, for almost every $a\in\R^p$, every root of $f_a$ near $\overline K$ is regular and every critical point $z$ of $F_{f_a}$ near $\overline K$ with $f_a(z)\ne0$ is nondegenerate, so $f_a\in\mathcal A_K$. Since $a\mapsto f_a$ is a continuous map $\R^p\to W$ (every linear map from a finite-dimensional space to a topological vector space is continuous), such $f_a$ exist in every neighbourhood of $f$ in $W$.

(ii) Let $K_j$ be the open balls of radius $j$. Then $\mathcal G\cap W=\bigcap_j(\mathcal A_{K_j}\cap W)$ by Proposition \ref{prop:entire}(ii), a countable intersection of open dense subsets of $W$ by (i). It is a dense $G_\delta$ subset by the Baire category theorem.

(iii) The $1$-jet of $c+Bz$ at any point $z$ is $(c+Bz,B)$, and this map is onto $\C^m\times\C^{m\times n}$. With $V=\{c+Bz\}$, the argument in (i) works on all of $\C^n$ at once and is Step 5 of the proof of Proposition \ref{prop:entire}: for every $f\in W$ and almost every $(c,B)$ we have $f+c+Bz\in\mathcal G$. This gives the density and the measure statement. If $W$ is finite-dimensional, Fubini's theorem applied to a decomposition $W=W'\oplus V$ shows that $W\setminus\mathcal G$ has measure zero.

The last statement holds because Proposition \ref{prop:entire}(iii) and (iv) concern a single map $f\in\mathcal G$.
\end{proof}

\begin{remark}\label{rem:entireW}
(1) The assumptions hold for $W=\mathcal O$, for the spaces $\PP^m$ of polynomial maps with all $d_i\ge1$, for the Banach spaces of entire maps $f$ with $\sup_z\norm{f(z)}e^{-\sigma\norm z^\rho}<\infty$, where $\rho,\sigma>0$, and for Hilbert spaces of entire maps of Fock type which contain the polynomials of degree at most $1$, since point evaluations and derivatives are bounded locally uniformly on such spaces.

(2) Assumption (b) cannot simply be dropped. If $W=\{f\in\mathcal O:\ f(0)=0,\ Df(0)=0\}$, then $0$ is a root of every $f\in W$ which is not regular, so $\mathcal G\cap W=\emptyset$. If $n\ge2$ and $W$ consists of the maps which depend only on $z_1$, then $\norm f^2$ is constant in $z_2,\dots,z_n$, so every critical point of $F_f$ is degenerate. In both cases the $1$-jets of the elements of $W$ do not fill $\C^m\times\C^{m\times n}$.

(3) Assumption (b) is sufficient but not necessary. The proof uses only that $u\mapsto u(z)$ is onto at roots $z$ of $f_a$, and that $u\mapsto Du(z)^*w+Df_a(z)^*u(z)$ is onto at points $z$ with $w=f_a(z)\ne0$.
\end{remark}


\begin{thebibliography}{99}
\bibitem{Alp} L. Alpöge, post on X, July 2026,
\url{https://x.com/__alpoge__/status/2079028340955197566}.
\bibitem{AF} A. Andreotti, T. Frankel, \emph{The Lefschetz theorem on hyperplane sections}, Ann. of Math. (2) \textbf{69} (1959), 713--717, \href{https://doi.org/10.2307/1970034}{doi:10.2307/1970034}.
\bibitem{BCR} J. Bochnak, M. Coste, M.-F. Roy, \emph{Real algebraic geometry}, Ergebnisse der Mathematik und ihrer Grenzgebiete (3) \textbf{36}, Springer-Verlag, Berlin, 1998, \href{https://doi.org/10.1007/978-3-662-03718-8}{doi:10.1007/978-3-662-03718-8}.
\bibitem{Ch} E. M. Chirka, \emph{Complex analytic sets}, Mathematics and its Applications (Soviet Series) \textbf{46}, Kluwer Academic Publishers, Dordrecht, 1989.
\bibitem{CE} K. Cieliebak, Y. Eliashberg, \emph{From Stein to Weinstein and back: symplectic geometry of affine complex manifolds}, Amer. Math. Soc. Colloq. Publ. \textbf{59}, Amer. Math. Soc., Providence, RI, 2012.
\bibitem{FHT} J. E. Forn\ae ss, M. Hu, T. T. Truong, \emph{Backtracking New Q-Newton's method for finding roots of meromorphic functions in 1 complex variable: Global convergence, and local stable/unstable curves}, arXiv:2412.02476.
\bibitem{FHTW1} J. E. Forn\ae ss, M. Hu, T. T. Truong, T. Watanabe, \emph{Schr\"oder's theorem for backtracking new Q-Newton's method}, Complex Anal. Synerg. \textbf{12} (2026), article 26, \href{https://doi.org/10.1007/s40627-026-00204-5}{doi:10.1007/s40627-026-00204-5}. arXiv:2312.12166.
\bibitem{FHTW2} J. E. Forn\ae ss, M. Hu, T. T. Truong, T. Watanabe, \emph{Backtracking New Q-Newton's method, Newton's flow, Voronoi's diagram and stochastic root finding}, Complex Anal. Oper. Theory \textbf{18} (2024), no. 5, article 112, \href{https://doi.org/10.1007/s11785-024-01558-6}{doi:10.1007/s11785-024-01558-6}. arXiv:2401.01393.
\bibitem{GP} V. Guillemin, A. Pollack, \emph{Differential topology}, Prentice-Hall, Englewood Cliffs, NJ, 1974.
\bibitem{Hi} M. W. Hirsch, \emph{Differential topology}, Graduate Texts in Mathematics \textbf{33}, Springer-Verlag, New York, 1976.
\bibitem{HLPT} J. Hauenstein, J. Lopez Garcia, T. S. Pham and T. T. Truong, \emph{A local method to certify solutions to overdetermined polynomial systems}, in preparation.    
\bibitem{HJ} R. A. Horn, C. R. Johnson, \emph{Matrix analysis}, 2nd ed., Cambridge University Press, 2013.
\bibitem{MO} MathOverflow, Question 431986 (2022), \url{https://mathoverflow.net/questions/431986}.
\bibitem{SS} M. Shub, S. Smale, \emph{On the existence of generally convergent algorithms}, J. Complexity \textbf{2} (1986), 2--11.
\bibitem{T} T. T. Truong, \emph{Backtracking New Q-Newton's method: a good algorithm for optimization and solving systems of equations}, arXiv:2209.05378.
\bibitem{T2} T. T. Truong, \emph{Backtracking New Q-Newton's method}, preprint, Research Square (2026), \href{https://doi.org/10.21203/rs.3.rs-9111824/v1}{doi:10.21203/rs.3.rs-9111824/v1}.
\bibitem{TTNNNH} T. T. Truong, T. D. To, H.-T. Nguyen, T. H. Nguyen, H. P. Nguyen, M. Helmy, \emph{A fast and simple modification of Newton's method avoiding saddle points}, J. Optim. Theory Appl. \textbf{199} (2023), no. 2, 805--830, \href{https://doi.org/10.1007/s10957-023-02270-9}{doi:10.1007/s10957-023-02270-9}. arXiv:2006.01512.
\bibitem{Y} M. Yoshinaga, \emph{Hyperplane arrangements and Lefschetz's hyperplane section theorem}, Kodai Math. J. \textbf{30} (2007), no. 2, 157--194, \href{https://doi.org/10.2996/kmj/1183475510}{doi:10.2996/kmj/1183475510}. arXiv:math/0507311 (we use the numbering of the arXiv version).
\end{thebibliography}
\end{document}